%% file: main.tex
\documentclass[11pt,letterpaper]{article}
\usepackage[letterpaper,left=1.10in,right=1.10in,top=1.06in,bottom=1.05in,headheight=15pt,headsep=15pt]{geometry}
\usepackage[T1]{fontenc}
\usepackage{lmodern}
\usepackage{amsmath,amssymb,amsthm,booktabs,xcolor}
\usepackage{microtype,fancyhdr}
\AtBeginDocument{\setlength{\abovedisplayskip}{9pt plus 2pt minus 3pt}
\setlength{\belowdisplayskip}{9pt plus 2pt minus 3pt}}
\usepackage[bookmarksnumbered=true]{hyperref}
\input{glyphtounicode}
\definecolor{link}{RGB}{19,71,91}
\hypersetup{colorlinks=true,linkcolor=link,urlcolor=link,citecolor=link,
 pdftitle={Missing Frobenius traces through genus two},
 pdfauthor={Kevin Vissuet},
 pdfsubject={Number theory. Elliptic curves and modular curves},
 pdfkeywords={Frobenius traces, Galois representations, elliptic curves, modular curves},
 pdflang={en-US},pdfdisplaydoctitle=true}
\title{Missing Frobenius traces through genus two}
\author{Kevin Vissuet}
\date{}
\newcommand{\Z}{\mathbb Z}
\newcommand{\Q}{\mathbb Q}
\newcommand{\F}{\mathbb F}
\newcommand{\Zh}{\widehat{\Z}}
\newcommand{\GL}{\mathrm{GL}_2}
\newcommand{\SL}{\mathrm{SL}_2}
\newcommand{\tr}{\operatorname{tr}}
\newcommand{\id}{\mathrm{I}}
\newcommand{\Gal}{\operatorname{Gal}}

\newcommand{\GT}{\mathcal T}

\newcommand{\sgn}{\operatorname{sgn}}
\newcommand{\arx}[1]{\href{https://arxiv.org/abs/#1}{arXiv:#1}}
\newcommand{\doi}[1]{\href{https://doi.org/#1}{doi:#1}}
\newtheorem{theorem}{Theorem}
\newtheorem{lemma}[theorem]{Lemma}
\newtheorem{proposition}[theorem]{Proposition}
\newtheorem{corollary}[theorem]{Corollary}
\theoremstyle{remark}
\newtheorem{example}[theorem]{Example}
\begin{document}
\thispagestyle{plain}
\makeatletter
\begin{center}
{\LARGE\bfseries \@title\par}
\vspace{0.9em}
{\large \@author\par}
\end{center}
\makeatother
\vspace{0.45em}
\begin{abstract}
We classify, through genus two, the maximal open subgroups of
$\GL(\Zh)$ with full determinant that omit a trace modulo some integer.
We sharpen the level bound and correct the genus-zero parametrizations
in earlier work. The census gives $52$, $95$ and $51$ conjugacy classes
in genera zero, one and two, respectively. For exactly $50$ classes,
the elliptic curves over $\Q$ whose adelic images lie in a conjugate
of the group have infinitely many distinct $j$-invariants.
The only two genus-one curves in the census whose Jacobians have
positive rank have no real points. For each fixed positive genus the set of rational
$j$-invariants arising in this way is finite. Combining the census with published
rational point results, we determine the allowed twists through genus
two. Beyond the corrected genus-zero families, the only additional
non-CM invariant is $-13824$, with four quadratic twists.
\end{abstract}

\pdfbookmark[1]{Introduction}{intro}
\section*{Introduction}
Let $E/\Q$ be an elliptic curve. At a prime $p$ of good reduction,
write $a_p(E)=p+1-\#E(\F_p)$. If the Galois action on $E[m]$
omits a trace $r$ modulo $m$, then $a_p(E)\not\equiv r\pmod m$
for every such $p\nmid m$. One finite calculation can therefore
rule out an entire progression of traces. Which elliptic curves
admit an obstruction of this kind?

We study the problem by containment. Write $G$ for an open subgroup
of $\GL(\Zh)$ with full determinant that omits a trace and is maximal
with this property. Maximality is imposed before fixing the genus.
Put $P=\langle G,-\id\rangle$ and let $X_P$ be the compact modular
curve with its map to the $j$-line. We assign to $G$ the genus of $X_P$.
Several groups $G$ can give the same $P$ up to conjugacy while
imposing different conditions on twists.

\begin{center}
\small
\renewcommand{\arraystretch}{1.17}
\begin{tabular}{@{}cccc@{}}
\toprule
Genus & Classes of $G$ & Classes of $P$ & Classes of $G$ with infinitely many $j$-values\\
\midrule
$0$ & $52$ & $27$ & $50$\\
$1$ & $95$ & $63$ & $0$\\
$2$ & $51$ & $21$ & $0$\\
\bottomrule
\end{tabular}
\end{center}

Here conjugacy is in $\GL(\Zh)$. The last column counts groups
containing, up to a change of basis, the adelic images of elliptic
curves over $\Q$ with infinitely many distinct invariants. We do
not require the image to equal $G$. A single invariant can account
for infinitely many $\Q$-isomorphism classes.

\paragraph{Finiteness in positive genus.}
The question in \cite[pp.~134--135]{V} and \cite[\S7]{JV} concerns
the genus-one case. Among the $63$ classes of $P$, the Jacobian has
rank zero in $61$ cases. In the two remaining cases the Jacobian has
rank one, but the modular curve has no real point
(Theorem~\ref{h:census}). Together with Faltings' theorem and the
effective bound of Proposition~\ref{h:effective}, this proves
finiteness of the union of the rational invariants for each fixed
positive genus (Corollary~\ref{h:answer}).

\newpage
\paragraph{Explicit curves.}
Theorem~\ref{h:lists} determines the invariants and twists in genera
one and two using, in particular, the rational point results of
Mayle and Rouse~\cite{hMR}. There are $17$ invariants in genus one
and $8$ in genus two. These sets overlap with each other and with
the genus-zero families. After removing the latter, the only
remaining non-CM invariant is $-13824$. The four classes are
\[
 D y^2=x^3-96x-384,\qquad D\in\{-6,-2,2,6\}.
\]
Section~\ref{h:ex} gives a direct check at level $12$.

\paragraph{Corrections to earlier work.}
This paper revisits my dissertation~\cite{V} and my joint work
with Nathan Jones~\cite{JV}. Theorem~\ref{main} replaces the
determinant descent argument and gives a sharper level bound.
The new enumeration recovers the $52$ genus-zero classes
(Theorem~\ref{groups}). The associated twist conditions require
several changes. For example, the earlier tables omit twists at
infinitely many distinct invariants (Proposition~\ref{infinite}).
Even with the corrected functions, restricting to affine
parameters loses every twist at $j=4374$ (Corollary~\ref{infinity}).
For applications, Theorem~\ref{ariththm} and
Proposition~\ref{prop-special} give the genus-zero test, with
generators and functions in Appendices~\ref{generators}
and~\ref{formulas}. Section~\ref{tables} compares the different
versions of the published formulas.

\section{The level bound}\label{level}
Write $R_m=\Z/m\Z$ and let $\rho_m$ denote reduction on scalars or matrices. For an open subgroup $G\leq\GL(\Zh)$ write $G(m)=\rho_m(G)$ and $\GT(G)=\{\tr g:g\in G\}$. Write $M$ for the least positive integer such that $G$ contains the principal $\GL$-kernel of level $M$, and $s$ for the corresponding level of $G\cap\SL(\Zh)$ in $\SL(\Zh)$. Each level divides every admissible modulus, since the product of two principal kernels is the kernel at the greatest common divisor of their levels, prime by prime. In particular $s\mid M$.

Assume $\det G=\Zh^\times$. Following \cite[(5)]{JV}, call $G$ \emph{maximal missing trace} if $\tr G(M)\ne R_M$ and no strictly larger open subgroup omits a trace at its own level. This agrees with maximality up to conjugacy since a strict overgroup has smaller index. Put
\[
 H=G(s),\qquad A=\frac{H\cap\SL(R_s)}{[H,H]},\qquad L=s\gcd(s,\exp A).
\]
The exponent of the trivial group is one. If $s=1$, full determinant gives $G=\GL(\Zh)$ and we take $A=1$.

\begin{theorem}\label{main}
For every open $G$ with full determinant one has $\GT(G)=\rho_L^{-1}(\tr G(L))$. If $G$ is maximal missing trace, then
\[
                   M\mid L\mid s^2,
\]
and the determinant modulo $M$ factors through $G(s)$.
\end{theorem}

Let $d_G$ be the largest divisor of $|A|$ supported on primes dividing $s$. The earlier conclusion $M\mid s d_G$ of \cite[Props.~3.1.1 and~4.1.1]{V} and \cite[Prop.~3.2]{JV} follows since $\gcd(s,\exp A)\mid d_G$. The proof below avoids the descent assertion of \cite[Lemma~2.1.2]{V} and \cite[Lemma~2.2]{JV}, which fails as stated.

For example, the old multiple is $6160$ for a group containing the adelic image of $y^2=x^3-x$, whereas $L=M=1540$. Theorem~\ref{products} gives two families with unbounded improvement. Proposition~\ref{own} explains why, among maximal missing trace groups containing the image of an elliptic curve over $\Q$, strict improvement requires proper containment.

\section{Trace sets at fixed determinant}\label{lifting}
For $g\in\GL(\Zh)$ let $c_s(g)$ be the largest divisor of $s$ modulo which $g$ is scalar. Thus
\[
 c_s(g)=\gcd(s,g_{12},g_{21},g_{11}-g_{22}),
 \qquad K_s=\ker\bigl(\SL(\Zh)\longrightarrow\SL(R_s)\bigr),
\]
where any representatives modulo $s$ suffice. The coset $gK_s$ is the entire fiber at the reduction and determinant of $g$. Indeed, if $x$ has the same data then $g^{-1}x\in K_s$. The same fiber is obtained in any subgroup containing $g$ and $K_s$.

\begin{lemma}\label{lift}
For every $s\ge1$ one has
\begin{equation}\label{step}
                  \tr(gK_s)=\tr g+s\,c_s(g)\Zh.
\end{equation}
\end{lemma}
\begin{proof}
Work over $\Z_p$. Put $b=v_p(s)$ and $c=v_p(c_s(g))$. For $b=0$ the companion matrix with rows $(0,-\det g)$ and $(1,r)$ realizes every trace $r$. Suppose $b>0$. If $x=g+p^bX$ has determinant $\det g$, then
\[
     \tr(\operatorname{adj}(g)X)=-p^b\det X.
\]
For $c>0$ the adjugate is scalar with unit scalar modulo $p^c$, so $\tr X$ is divisible by $p^c$. This divisibility is automatic when $c=0$. Thus $\tr x\equiv\tr g\bmod p^{b+c}$.

For $c<b$, consider the three matrices
\[
       N=E_{21},\qquad E_{12},\qquad
                      \begin{pmatrix}1&1\\-1&-1\end{pmatrix},
\]
where $E_{ij}$ are matrix units. Their traces and determinants vanish. The values of $\tr(gN)$ are $g_{12}$, $g_{21}$ and $g_{11}-g_{22}-g_{12}+g_{21}$. At least one has valuation $c$. With this choice, the matrices $g(\id+p^bzN)$ for $z\in\Z_p$ give the entire progression.

For $c=b$, choose $\lambda$ lifting the scalar modulo $p^b$. For any $r\equiv\tr g\bmod p^{2b}$ we have
\[
 \lambda(r-\lambda)-\det g=\lambda(r-\tr g)-\det(g-\lambda\id)\in p^{2b}\Z_p.
\]
Consequently
\[
 \begin{pmatrix}
 \lambda&p^b\\
 (\lambda(r-\lambda)-\det g)/p^b&r-\lambda
 \end{pmatrix}
\]
has reduction $g\bmod p^b$, trace $r$ and determinant $\det g$. The local choices combine because $K_s$ is a product of its local factors.
\end{proof}

The scalar calculation is related to the determinant expansion in \cite[(3.4), Thm.~3.2]{DKS}. For the separation of scalar and cyclic parts, see \cite[Lemma~2.1 and Thm.~2.2]{AOPV}. Counts organized by the largest scalar modulus appear in \cite[Secs.~3.1 and 3.3]{CJS}. Here the reduction matrix itself stays fixed.

\begin{proof}[Proof of Theorem~\ref{main}]
Assume $s>1$. Since $K_s\subseteq G$, Lemma~\ref{lift} shows that $\GT(G)$ is a union of full residue classes modulo $s^2$. Set
\[
 B=G(s^2),\qquad K=\ker(B\to H),\qquad
 U=\ker(R_{s^2}^\times\to R_s^\times),\qquad V=\det K.
\]
The map $z\mapsto 1+sz$ identifies the additive group $R_s$ with $U$. Write $D=[U:V]$. Then $D\mid s$, $V=1+sD R_{s^2}$ and $U/V$ is cyclic of order $D$.

Taking the determinant of a lift in $B$ gives a well-defined surjection
$H\to R_{s^2}^\times/V$. Its restriction to $H\cap\SL(R_s)$ has image $U/V$, by full determinant. This restriction kills $[H,H]$. Hence $D\mid\exp A$ and $sD\mid L$.

The group $K$ contains every determinant-one matrix modulo $s^2$ congruent to $\id$ modulo $s$. Indeed, any invertible adelic lift can be multiplied on the left by $\operatorname{diag}((\det g)^{-1},1)$, where $g$ is that lift, to give a lift in $K_s$. If $x\in\GL(R_{s^2})$ reduces to $\id$ modulo $sD$, then $\det x\in V$. Choose $k\in K$ with this determinant. We have $xk^{-1}\in K$, hence $x\in K$.

It follows that $B$ is the full inverse image of $G(sD)$. Every lift of a trace from $sD$ to $s^2$ occurs in $B$, by adding a multiple of $sD$ to one diagonal entry. All primes dividing $s^2$ divide $sD$, so invertibility is preserved. Thus
\[
 \GT(G)=\rho_{sD}^{-1}\bigl(\tr G(sD)\bigr)=\rho_L^{-1}\bigl(\tr G(L)\bigr).
\]
If $G$ is maximal missing trace, the open overgroup $\rho_{sD}^{-1}(G(sD))$ has the same trace set and must equal $G$. Indeed, a group determined at a modulus $m$ and having every trace modulo $m$ has all adelic traces. At primes dividing $m$ one adjusts a diagonal entry, and elsewhere one uses companion matrices. This proves $M\mid sD$.

The determinant modulo $sD$ factors through $H$, since $V$ is trivial modulo $sD$. Under maximality we in fact have $M=sD$. Otherwise $\operatorname{diag}(1,1+M)$ modulo $sD$ is invertible and belongs to $G(sD)$ by reduction modulo $M$. It is the identity modulo $s$ but has determinant different from one modulo $sD$. This contradicts the factorization.

In fact, for a maximal missing trace group, the moduli $n$ at which $G(n)$ omits a trace are exactly the multiples of $M$. If $G(n)$ omits a trace, so does its full inverse image in the adelic group. Its own level divides $n$, and fullness there would give every adelic trace by the argument above. Hence maximality forces this inverse image to equal $G$ and $M\mid n$. The converse follows by reduction.
\end{proof}

\section{The correction to determinant descent}\label{descent}
When excluding prime powers $p^\alpha$ away from $s$, the fixed-determinant and full-trace assertions in \cite[pp.~22, 26]{V}, p.~9 of the preprint and \cite[p.~13]{JV} should use the modulus $p^\alpha$ throughout. The companion matrix in Lemma~\ref{lift} works over that ring.

The earlier lemma assumes $s\mid m\mid M$ and that every prime dividing $M$ divides $s$. Its proof uses the equality
\begin{equation}\label{kernel}
 \ker(G(M)\to G(m))=\ker(\SL(R_M)\to\SL(R_m)).
\end{equation}
The level of the inverse image of $G(M/p)$ can be smaller than $M/p$. Thus one cannot simply apply induction at that modulus in the proof of \cite[(2.4)]{V} or \cite[(16)]{JV}.

\begin{example}\label{failure}
Let $\varepsilon$ be the sign of the permutation of the three nonzero vectors of $\F_2^2$. Take the character $\chi:R_8^\times\to\{\pm1\}$ with kernel $\{1,7\}$. Consider
\[
 G=\{g\in\GL(\Zh):\varepsilon(g\bmod2)=\chi(\det g\bmod8)\}.
\]
An elementary shear can reverse the sign without changing the determinant, so $G$ has full determinant. Its determinant-one part is the preimage of $A_3$ modulo $2$, giving $s=2$. The matrix $\operatorname{diag}(1,5)$ modulo $8$ is excluded, so $M=8$. Multiplying a lift by this matrix reverses the character and preserves reduction modulo $4$. Hence $G(4)=\GL(R_4)$, with inverse-image level one. The kernel at the intermediate step from $4$ to $2$ has order $16$, whereas the corresponding special-linear kernel has order $8$. Here $s^2=4$, so Lemma~\ref{lift} lifts the full trace set
modulo four to every adelic trace. At $m=2$ the left side of \eqref{kernel} contains $\id$ and $\operatorname{diag}(1,7)$ modulo $8$, with distinct determinants.
\end{example}

\begin{proposition}\label{repair}
Let $G$ be open, with $s\mid m\mid M$ and every prime divisor of $M$ dividing $s$. Suppose in addition that
\[
                   v_2(m)\ne1\quad\text{or}\quad v_2(M)\le2.
\]
Then \eqref{kernel} holds. There is a unique homomorphism $\delta:G(m)\to R_M^\times$ giving
\[
 G(M)=\{x\in\GL(R_M):x\bmod m\in G(m),\ \det x=\delta(x\bmod m)\}.
\]
It reduces to the ordinary determinant modulo $m$. For full determinant, $\delta$ is onto and maps $G(m)\cap\SL(R_m)$ onto $\ker(R_M^\times\to R_m^\times)$.
\end{proposition}
\begin{proof}
The left side $J$ of \eqref{kernel} contains the right side by the same lift adjustment used above. Its determinants lie in the product of the kernels of reduction of units from $p^a$ to $p^b$, with $a=v_p(M)$ and $b=v_p(m)\ge1$ for $p\mid M$. These kernels are cyclic $p$-groups. For odd $p$ or $b\ge2$, expansion by the binomial theorem gives $v_p((1+p^b)^{p^i}-1)=b+i$ by induction. The remaining case has order at most two.

If $\det J$ were nontrivial, it would contain an element of prime order $p$. The element is trivial away from $p$ and generates the last unit layer at $p$, the units congruent to one modulo $p^{a-1}$. Here $a>b$, so $m\mid M/p$. For every $x\equiv\id\bmod M/p$ in $\GL(R_M)$, there would be $k\in J$ with $\det k=\det x$. Then $xk^{-1}$ lies in the right side of \eqref{kernel}, giving $x\in J$ and contradicting the minimality of $M$. Thus $\det J=1$. Taking determinants of lifts now gives the map, its uniqueness and the stated images. Conversely, a matrix satisfying the graph conditions differs from a lift in $G(M)$ by a matrix in the determinant-one kernel, so lies in $G(M)$.
\end{proof}
The extra hypothesis holds automatically for maximal missing trace groups by Theorem~\ref{main}. The theorem was proved independently of Proposition~\ref{repair}.

\input{admissibility}

\section{A curve's image and its overgroups}\label{actual}
Write $G_E$ for the image of $\Gal(\overline{\Q}/\Q)$ on the torsion of an elliptic curve $E/\Q$ in compatible bases. The distinction between $G_E=G$ and $G_E\subseteq G$ matters for the size of the improvement.

\begin{proposition}\label{own}
If a maximal missing trace group $G$ satisfies
$G\cap\SL(\Zh)=\overline{[G,G]}$, then $A$ is cyclic of order $M/s$. In particular, if $G=G_E$, then
\[
                        M=L=s d_G.
\]
\end{proposition}
\begin{proof}
Theorem~\ref{main} gives $s\mid M\mid s^2$ and a determinant map on $H$. Its restriction to $H\cap\SL(R_s)$ induces a surjection
\[
 A\longrightarrow\ker(R_M^\times\to R_s^\times)\simeq\Z/(M/s)\Z,
\]
where the last identification uses $z\mapsto1+sz$. If the class of $h$ maps to one, lift $h$ to $g\in G$ with $\det g\equiv1\bmod M$. Multiplication by $\operatorname{diag}((\det g)^{-1},1)$ preserves membership in $G$ and reduction modulo $M$. The resulting determinant-one element reduces into $[H,H]$ by hypothesis, so the map is injective. Since $M/s\mid s$, the two multiples agree with $M$.

For $G_E$, the determinant is the cyclotomic character by the Weil pairing. Its kernel in the absolute Galois group is the closed commutator subgroup by Kronecker--Weber. Passing to the image gives the required equality. Compare \cite[Lemma~1.7]{Zyw} for the dual non-CM image. Inverse transpose preserves the determinant-one subgroup and the commutator condition.
\end{proof}

\begin{theorem}\label{products}
Let $n>1$ be squarefree, coprime to $6$, with $k$ prime factors. There are maximal missing trace groups $G_4(n)$ and $G_3(n)$ with the following invariants. Write $C_j$ for a cyclic group of order $j$.
\[
\begin{array}{c@{\qquad}ccccc}
\toprule
 &s & M & A & s d_G & L\\
\midrule
 G_4(n)&2n&4n&C_3\times C_2^k & 2^{k+1}n &4n\\
 G_3(n)&6n&6n&C_2^{k+1} & 2^{k+1}\cdot6n &12n\\
\bottomrule
\end{array}
\]
For every odd $k$, these groups can be chosen to contain, respectively, the adelic images of the fixed curves
\[
 E_4:\ y^2=x^3-x,\qquad E_3:\ y^2=x^3-15x-22.
\]
Both containments are proper even modulo the respective levels $M$.
\end{theorem}
The ratios $s d_G/L$ are $2^{k-1}$ and $2^k$, respectively. Taking arbitrarily large odd $k$ gives unbounded improvement for each fixed curve. Both curves have complex multiplication. The examples concern containment. We impose no genus restriction and make no claim that $M$ is the first obstruction for the curve.

\section{Proof of Theorem~\ref{products}}\label{examples}
\subsection{Local choices}
For each $p\mid n$, take a quadratic algebra $D_p$ over $\F_p$, either $\F_{p^2}$ or $\F_p\times\F_p$. On its underlying vector space let $T_p$ be its group of units acting by multiplication. Let $\sigma$ be the nontrivial algebra involution and set
\[
 N_p=T_p\rtimes\langle\sigma\rangle,\qquad
 \eta_p:N_p\longrightarrow\{\pm1\},\quad\ker\eta_p=T_p.
\]
In a basis $1,u$ with $u^2=d\in\F_p^\times$ and $\sigma(u)=-u$, the two parts have the form
\[
 T_p=\left\{\begin{pmatrix}a&db\\ b&a\end{pmatrix}:a^2-db^2\ne0\right\},
 \qquad T_p\sigma,\quad \sigma=\operatorname{diag}(1,-1).
\]
Both signs allow every nonzero determinant, since the norm is onto. The positive part allows every trace, while the negative part has only trace zero. Indeed $2a$ can be prescribed and at most two values of $b$ are then excluded.

\begin{lemma}\label{cosets}
For $z\in\GL(\F_p)$ and $t\ne0$, the set of signs $\eta_p(w)$ with $w\in N_p$ and $\tr(wz)=t$ is $\{\eta_p(z)\}$ if $z\in N_p$, and is $\{1,-1\}$ otherwise.
\end{lemma}
\begin{proof}
The first assertion follows from the trace sets above. Write $z=\left(\begin{smallmatrix}r&s'\\h&v\end{smallmatrix}\right)$. The two trace forms on $(a,b)$ are
\[
           a(r+v)+b(s'+dh),\qquad a(r-v)+b(s'-dh).
\]
If either is identically zero, $z$ is in $T_p\sigma$ or $T_p$, respectively. Otherwise each equation with value $t$ describes a line of $p$ points avoiding the origin. The singular locus $a^2-db^2=0$ consists of at most two lines through the origin or just the origin. At least one admissible point remains for each sign.
\end{proof}

Also $[N_p,N_p]=\ker(\det|_{T_p})$. Indeed commutators with $\sigma$ give the image of $c\mapsto\sigma(c)c^{-1}$. Its kernel is the scalar group of order $p-1$, so its image is the whole norm-one group. The quotient by this image is abelian.

\subsection{The two subgroups}
Write $N=\prod_{p\mid n}N_p$ and $\eta(Z)=\prod_{p\mid n}\eta_p(Z_p)$. Put
\[
 P=\{X\in\GL(R_4):\varepsilon(X\bmod2)=1\},\quad
 B_3=\left\{\begin{pmatrix}a&b\\0&d\end{pmatrix}\in\GL(\F_3)\right\}.
\]
For $Y\in B_3$ let $\alpha(Y)=Y_{11}$. Identify $R_4^\times$ and $\F_3^\times$ with $\{\pm1\}$ using the residue of $-1$ in each case. Take $G_4(n)$ and $G_3(n)$ to be the full inverse images of the following subgroups in Chinese remainder coordinates.
\begin{align*}
 \Gamma_4&=\{(X,Z)\in P\times N:\det X=\eta(Z)\}
                                      &&\text{modulo }4n,\\
 \Gamma_3&=\{(X,Y,Z)\in\GL(\F_2)\times B_3\times N:
            \varepsilon(X)=\alpha(Y)\eta(Z)\}
                                      &&\text{modulo }6n.
\end{align*}
The determinant is full in both cases. In the first, $k\ge1$ permits either product of signs at fixed determinants. In the second one can choose the sign at $2$ freely.

Each even permutation modulo two lifts to either prescribed odd determinant modulo four by rescaling one row. For $X\in P$, either $X\bmod2$ has order three, giving traces $1,3\bmod4$ for each fixed odd determinant by Lemma~\ref{lift}, or $X\equiv\id\bmod2$. In the latter case
$\tr X=1+\det X\bmod4$ by expanding $\det(X-\id)$. In $\GL(\F_2)$, trace one forces positive sign and trace zero allows both signs. In $B_3$, trace one forces $\alpha=-1$, trace two forces $\alpha=1$, and trace zero allows both. The omitted residues are exactly
\begin{align}
 \Gamma_4:\ &r\equiv0\bmod4,\qquad \gcd(r,n)=1, \label{miss4}\\
 \Gamma_3:\ &r\equiv1\bmod6,\qquad \gcd(r,n)=1. \label{miss3}
\end{align}
Indeed any zero trace at a prime of $n$ allows both local signs. If every such trace is nonzero, the product of the signs is forced to be positive.

\subsection{Maximality}
We show that each outside right coset supplies every omitted residue. Fix such a residue. For a translate by a tuple with last component $z$, choose $Z$ so that the traces of $Z_p z_p$ have the prescribed values. By Lemma~\ref{cosets}, $\eta(Z)$ can be chosen arbitrarily if $z\notin N$, and must equal $\eta(z)$ otherwise.

For $\Gamma_4$ let $x$ be the component of the translating tuple at $4$. We need $X\in P$ with $\tr(Xx)=0$ and $\det X=\eta(Z)$. If $x\notin P$, take
\[
 X=T x^{-1},\qquad T=\begin{pmatrix}0&-v\\1&0\end{pmatrix},
                   \qquad v=\det x\cdot\eta(Z).
\]
Then $T$ has odd permutation sign modulo two, as does $x$, so $X\in P$. If $x\in P$, take $T=\operatorname{diag}(1,-1)$ and $X=Tx^{-1}$. The required sign $-\det x$ is available when $z\notin N$. When $z\in N$ it equals $\eta(z)$ because $(x,z)$ is outside $\Gamma_4$.

For $\Gamma_3$ write $(x,y,z)$ for the translating tuple. Choose $X$ so that $Xx$ is a three-cycle, forcing $\varepsilon(X)=\varepsilon(x)$. If $y\notin B_3$, its lower left entry is nonzero. For either value of $\alpha(Y)$, varying the upper right entry of $Y$ makes $\tr(Yy)=1$ possible. If $y\in B_3$, choose $Yy=-\id$, forcing $\alpha(Y)=-\alpha(y)$. When $z\notin N$ the remaining sign is free. When $y\in B_3$ and $z\in N$, the required equality $\varepsilon(x)=-\alpha(y)\eta(z)$ follows from being outside $\Gamma_3$.

Thus every strict overgroup at the defining modulus has every trace there. All adelic overgroups contain the principal kernel at that modulus, so the same assertion holds adelically.

\subsection{Levels and commutators}
For $G_4(n)$ the kernel $K_{2n}$ is contained in the group. The factor $2$ in $2n$ is necessary since an upper transvection at $2$ with odd upper entry has odd sign. Each $p\mid n$ is necessary since $p$ does not divide $|N_p|$, so a nonidentity unipotent at $p$ is excluded. Here and below the other components can be taken to be identities. Thus $s=2n$. The component $\operatorname{diag}(1,-1)$ modulo $4$ violates the defining relation while reducing to the identity modulo $2$, hence $M=4n$. We have
\[
                         H=A_3\times N
\]
because every even permutation at $2$ lifts with either odd determinant. The commutator calculation above and the two signs possible at determinant one give $A\simeq C_3\times C_2^k$.

For $G_3(n)$ the same transvections force the factors $2$ and $p\mid n$, and a lower transvection at $3$ forces the factor $3$. Hence $s=M=6n$. Write $U_3$ for the upper unitriangular subgroup. Then
\[
 [\Gamma_3,\Gamma_3]=A_3\times U_3\times
             \prod_{p\mid n}\ker(\det|_{T_p}).
\]
The quotient by the right side is abelian. For the reverse inclusion, conjugate $A_3$ by a lift of a transposition and $U_3$ by a lift of $\operatorname{diag}(1,-1)$ at $3$. Each action inverts a cyclic group of order three. For each $p$, take commutators of the isolated factor $T_p$ with a lift of $\sigma$ paired with an odd permutation at $2$. These generate the displayed norm-one factor. On the determinant-one subgroup, $\alpha$ and the $k$ signs $\eta_p$ can be prescribed independently by adjusting $\varepsilon$. Their common kernel is the displayed commutator group. Thus $A\simeq C_2^{k+1}$, giving the asserted table since $3\nmid n$.

\subsection{The elliptic curves}
For $E_4$ all points of order two are rational. The automorphism
$(x,y)\mapsto(-x,iy)$ acts on $E_4[p]$ by an operator $T$ satisfying $T^2=-\id$. Complex conjugation sends $T$ to $-T$, so $T$ is nonscalar. Thus $D_p=\F_p[T]$ is the quadratic algebra defined by $t^2+1$ and $E_4[p]$ is its regular module, by taking a cyclic vector. The centralizer of $T$ in $\GL(\F_p)$ is $T_p$, since endomorphisms of the regular module are multiplications. The elements conjugating $T$ to $-T$ form $T_p\sigma$. Consequently each $\eta_p$ on the image is the character of $\Q(i)$. This is exactly the determinant modulo $4$ by the Weil pairing. For odd $k$ their product is the same character. The image is proper since it is trivial modulo $2$, whereas $G_4(n)$ projects onto $A_3$ there.

For $E_3$ the factorization $x^3-15x-22=(x+2)(x^2-2x-11)$ gives the sign character of $\Q(\sqrt3)$ at $2$. The point $(-3,2i)$ has order three, since its tangent has slope $-3i$ and meets the cubic with multiplicity three. Take this point first in a basis at $3$. Then the image is upper triangular and $\alpha$ is the character of $\Q(i)$.

The curve $y^2=x^3-1$ admits the rational $2$-isogeny to $E_3$ given by
\[
    (x,y)\longmapsto
    \left(x+\frac3{x-1},\ y\left(1-\frac3{(x-1)^2}\right)\right).
\]
Substitution verifies the equation. The map extends on the smooth projective curves, sends the origin to the origin and has degree two by the first coordinate. Conjugation by the isogeny in the rational isogeny category identifies their geometric endomorphism algebras, so the target also has complex multiplication. The isogeny identifies their $p$-torsion for $p\mid n$. On the source, $(x,y)\mapsto(\zeta_3 x,y)$ gives an operator $T$ with $T^2+T+\id=0$, as the three points in a generic orbit lie on a horizontal line. Complex conjugation takes $T$ to $T^{-1}\ne T$. The same regular module argument with $D_p=\F_p[T]$ now identifies each $\eta_p$ with the character of $\Q(\sqrt{-3})$. For odd $k$ the product $\alpha\eta$ is the character of $\Q(\sqrt3)$, as required. The rational root $-2$ gives a fixed nonzero vector at $2$, whereas $\Gamma_3$ projects onto $\GL(\F_2)$. This proves proper containment and completes the proof of Theorem~\ref{products}.\hfill$\square$

\begin{example}
For $G_3(5)$ with $D_5=\F_{25}$, the missing traces are $1,7,13,19\bmod30$. Here $|N_5|=48$ and $|\Gamma_3|=1728$. The old and new multiples are $120$ and $60$. The curve $E_3$ has $j=54000$. For $G_4(5\cdot7\cdot11)$ one obtains
\[
                  s=770,\qquad s d_G=6160,\qquad L=M=1540.
\]
Here $1540$ is the level of the overgroup. The curve $E_4$ already misses trace one modulo two.
\end{example}

\input{census}
\input{arithmetic}
\input{conics}
\input{characters}
\input{exceptional}
\clearpage
\section{Corrections to the printed parametrizations}\label{tables}
There is a separate discrepancy between the derivation in \cite[p.~92]{V} and Table~III on p.~130. Put
\[
 J(u)=-\frac{(u^2-27)(u^2-3)^3}{u^2}.
\]
The two substitutions in the derivation are $u=6t^2$ and $u=-2t^2$. Thus the entries consistent with that derivation are
\[
       j_{12,2}(t)=J(6t^2),\qquad j_{12,3}(t)=J(-2t^2).
\]
The twists in these two rows remain $D$. The printed entries $J(6t)$ and $J(2t)$ have the same rational image, since both substitutions range over all nonzero rationals. Each printed map has degree eight. Each corrected map has degree sixteen. The same discrepancy occurs between p.~43 and Table~2 of \cite{JV}.

To see the effect on the parametrization, take $t=2$, $D=1$ in the printed row $(12,3,1)$. Then $j=24167/16$, and \cite[(1.9)--(1.10)]{V} give
\[
       E:\quad y^2=x^3+\frac{2610036}{3481}x+\frac{10440144}{3481}.
\]
The three generators for this row in \cite[p.~87]{V} are
\[
 \begin{pmatrix}5&11\\0&11\end{pmatrix},\qquad
 \begin{pmatrix}5&11\\0&7\end{pmatrix},\qquad
 \begin{pmatrix}2&1\\9&11\end{pmatrix}\pmod {12}.
\]
Starting with the identity and adjoining right products by these generators until stable gives $288$ elements. The only missing traces are $5$ and $7$. But at the good primes $37$ and $109$ the curve has $31$ and $93$ points, respectively, including the point at infinity. Thus $a_{37}=7$ and $a_{109}=17\equiv5\bmod12$, ruling out containment even up to conjugacy.

In fact there is no obstruction at any of the levels in \cite[(1.13)]{V}. In the table below the entry in position $r$, starting at zero, is a good prime $p\nmid m$ with $a_p(E)\equiv r\bmod m$. For the coefficients $a,b$ displayed above, each entry can be checked by $a_p(E)=-\sum_{x\in\F_p}(\frac{x^3+ax+b}{p})$.
\begin{center}\small
\begin{tabular}{@{}rl@{}}
\toprule
$m$ & Good primes in order of trace residue\\\midrule
8 & 43, 109, 19, 41, 71, 17, 23, 37\\
9 & 83, 61, 19, 41, 73, 193, 17, 31, 43\\
10 & 61, 89, 19, 41, 47, 181, 23, 17, 31, 113\\
12 & 71, 313, 19, 41, 199, 109, 23, 37, 43, 17, 31, 97\\
28 & 131, 313, 19, 41, 463, 277, 23, 37, 43, 113, 61, 97, 71, 409,\\
   & 73, 193, 199, 109, 67, 89, 283, 449, 47, 181, 211, 17, 31, 593\\
\bottomrule
\end{tabular}
\end{center}
Every level in that list divides one of these five moduli. Consequently Theorems~1.1.6 and 1.1.7 of \cite{V} cannot both hold with the tables as printed. The calculation identifies a defect in the parametrization. It gives no evidence for enlarging the level list.

\paragraph{The constant term at level six.}
Immediately after \cite[(69)]{JV}, and in the corresponding derivations on p.~27 of the preprint and p.~70 of \cite{V}, the formula for $a_{6;6,2}(t)$ repeats $a_{4;3,1}(-t^2)$. It should give $a_{6;3,1}(-t^2)=4a_{4;3,1}(-t^2)$. At $t=2$ the intended invariant is $10125/64$ and $A=a_{4;6,2}(2)=40500/3721$. Taking $B=A$ in $y^2=x^3+Ax+B$ gives $j=10368000/9721$. At $53$ both coefficients reduce to $20$, the discriminant is nonzero, and there are $51$ points. The trace $3$ is excluded by $(6,2,1)$. The uniform model of Section~\ref{arith} uses $B=4A$ before twisting.

\input{corrections}
\input{field8}
\input{versions}
\input{infinity}
\input{omissions}
\input{higher}

\phantomsection
\addcontentsline{toc}{section}{Computations and reproducibility}
\section*{Computations and reproducibility}
The proofs of Theorems~\ref{main} and~\ref{products} are independent of the checks below. For each proper divisor $s$ of $m$, partition the invertible matrices modulo $m$ by determinant modulo $m$ and reduction modulo $s$. Lemma~\ref{lift} predicts a single progression of traces with step $\gcd(m,sc_s(g))$ in the fiber of $g$. This finite version follows from \eqref{step}, since a lift with the right determinant modulo $m$ can be adjusted to match an exact determinant by rescaling one row by a unit congruent to one modulo $m$. All $122{,}149$ fibers obtained for $2\le m\le28$ passed this test.

For the two larger examples, partition each local general linear group into right cosets of the relevant character kernel. At $4$ use the determinant on $P$. For each local trace and coset representative $z$, record the signs of the elements $w$ for which $wz$ has that trace. A trace occurs in a translate of $\Gamma_j$ precisely when the local signs admit a choice with product one. Every outside coset supplied every omitted residue. The algebras at $p\mid n$ were defined by $t^2+1$ for $\Gamma_4$ and $t^2+t+1$ for $\Gamma_3$.

\begin{center}\small
\begin{tabular}{@{}lrrr@{}}
\toprule
Group & Modulus & Outside cosets & Missing residues\\\midrule
$G_3(5)$ & 30 & 79 & 4\\
$G_4(385)$ & 1540 & 69,299 & 240\\
$G_3(385)$ & 2310 & 123,199 & 240\\
\bottomrule
\end{tabular}
\end{center}

\paragraph{Reproducing the computations.}
The file \texttt{anc/README.txt} lists the
programs, data sources and commands. Genus-zero paths are relative
to \texttt{anc/zero/}. In \texttt{anc/positive/}, the directory
\texttt{checks/} contains the programs and \texttt{results/} the
tables. The auxiliary comparison \texttt{row-unions.csv} is stored
one level above these directories.

The genus-zero calculation starts with numerical records from
\cite{CP}. It enumerates the groups before comparing them with the
printed generators, then computes the resolvents and verifies the
identities defining the rational functions. The separate script
\texttt{covers.py} groups the generators by the conjugacy class
of $\langle G,-\id\rangle$ at its least general-linear level.
The positive-genus calculation uses the tables of
\cite{hTables,hCr} and the list of invariants in
\cite[Table~1]{hMR}. It does not use the assignments of rational
points to curves in \cite{hData}. The optional comparison with
those assignments is recorded separately. The earlier Magma
source files \cite{code} were inspected but were not executed.
The computations here rely on the external classification and
rational point results cited in the proofs.

\phantomsection
\addcontentsline{toc}{section}{Use of generative AI}
\section*{Use of generative AI}
I used OpenAI Codex extensively to identify and correct errors in
my dissertation and to compare its statements with my joint work
with Nathan Jones. Codex assisted with the literature search,
the formulation of the stronger results, the development of proofs
and counterexamples, the design and execution of the computations,
and the drafting and revision of this paper. This assistance
extended to the results in positive genus.

Separate Codex sessions checked arguments and repeated calculations.
One replication had access to hints about the expected results.
A second began with the task description and public inputs and
recorded its results before comparison. These sessions shared a
model family and computing environment. Their checks do not
constitute independent human review. I take responsibility for
the mathematics, computations, references and text.

\begingroup
\fontsize{9.6}{11.2}\selectfont
\clearpage
\phantomsection

\endgroup
\appendix
\input{generators}
\input{formulas}
\clearpage
\end{document}

%% file: admissibility.tex
\section{The admissibility condition}\label{sec-admissibility}
Let $G$ be maximal missing trace with $M>s$, set $d=M/s$ and put
$\widehat G=\rho_s^{-1}(H)$, where $H=G(s)$.
By Theorem~\ref{main} we have $d\mid s$ and a determinant lift
$\delta:H\to R_M^\times$. Thus $G(M)$ consists of all lifts of $h\in H$
of determinant $\delta(h)$, since the determinant-one reduction kernel
lies in $G(M)$. Maximality implies that $G(m)$ has full trace for every
proper divisor $m$ of $M$, by taking the full inverse image at $m$.

\begin{proposition}\label{prop-weak-admissibility}
The general-linear level of $\widehat G$ is $s$.
If $r$ is missing modulo $M$, every $h\in H$ with
$\tr h\equiv r\bmod s$ is scalar modulo at least one prime dividing $d$.
When $d$ is a prime power this gives the admissibility of
\cite[Def.~3.3]{JV}.
\end{proposition}
\begin{proof}
The scalar assertion follows immediately from Lemma~\ref{lift}.
Indeed, if $\gcd(c_s(h),d)=1$, the traces of the lifts of $h$ at
determinant $\delta(h)$ include every lift of $\tr h$ modulo $M$.
Here $c_s(h)$ is computed using any adelic lift.

To prove the level assertion, suppose $\widehat G$ descends to $s/p$,
and put $b=v_p(s)$. Then $H$ contains the isolated kernel $W$ of
reduction from $\GL(R_{p^b})$ to $\GL(R_{p^{b-1}})$, taking the target
to be trivial for $b=1$. The restriction of $\delta$ to
$W\cap\SL(R_{p^b})$ is nontrivial, since otherwise $G$ would contain
$K_{s/p}$. Its image in $\ker(R_M^\times\to R_s^\times)$ is a $p$-group.
Indeed, for $b>1$ the source is a $p$-group, and for $b=1$ it is
generated by transvections of order $p$. The target has order $d$,
so $p\mid d$. Write $a=v_p(M)>b$.

Choose a missing $r$ modulo $M$ and a matrix in $G(M)$ of trace
$r\bmod M/p$. Write $h$ for its reduction modulo $s$. With the
other components of $h$ unchanged, multiply its $p$-component by
elements of $W$ for $b>1$, or by elements of its determinant-one
subgroup for $b=1$. This preserves $\delta(h)$ away from $p$.
Indeed, each resulting change in $\delta(h)$ has $p$-power order
and is one modulo the prime-to-$p$ part of $s$. The unit reduction
kernels at the other primes have order prime to $p$.
If $b=1$, replace the $p$-component by a nonscalar companion matrix
of the same determinant and trace modulo $p$. Lemma~\ref{lift}
now gives the prescribed trace modulo $p^a$ with the new determinant.
Keeping all other components of the original matrix gives a contradiction.

For $b\ge2$, the matrix $\operatorname{diag}(1,1+p^{b-1})$ in $W$
has order $p$. Its determinant has no lift of order dividing $p$
modulo $p^{b+1}$ for odd $p$ or for $b\ge3$, by the binomial expansion.
It remains to handle $p=b=2$, where $a=3$ or $4$. If $h$ is nonscalar
modulo two we can lift directly as before. Otherwise we may take
the component modulo four to be any
\[
 h_2=\id+2X,\qquad X=\begin{pmatrix}t&x\\y&0\end{pmatrix},
 \qquad t,x,y\in\{0,1\},\quad 2+2t\equiv r\pmod4.
\]
Write $D$ for the resulting component of $\delta$ modulo $2^a$.
For fixed $t$, we have $D\equiv D_0+4(\alpha x+\beta y)\bmod8$,
since each isolated off-diagonal generator has determinant one
modulo four. For $a=4$, both coefficients vanish modulo two, since
a unit congruent to one modulo four whose square is one modulo
sixteen is one modulo eight. Every lift $g_2$ of determinant $D$
satisfies
\[
 \tr g_2\equiv1+D-\det(g_2-\id)\equiv1+D+4xy\pmod8.
\]
Choose $x\not\equiv\beta\bmod2$ and vary $y$ to attain $r$ modulo
eight. If $a=4$ then $x=1$, so $h_2$ is nonscalar modulo four
and Lemma~\ref{lift} permits either trace lift modulo sixteen.
Again the other components are unchanged, a contradiction.
\end{proof}

The published definition requires a \emph{single} trace residue modulo the level of $\widehat G$ whose entire fiber is scalar at \emph{every} prime dividing $d$. The prime in Proposition~\ref{prop-weak-admissibility} need not be
arbitrary. The last step in the proof of \cite[Prop.~3.4]{JV} treats
all matrices of the prescribed trace modulo $M/p$, but does not
justify passage to all matrices of the prescribed trace modulo $s$.
Even at the intermediate step the local lift must come from a
simultaneous lift. For example, for $(12,4,1)$ the identity modulo
six has trace $8\bmod 6$. The group contains
$\operatorname{diag}(5,7)$ modulo twelve, so its projection modulo
four contains $\operatorname{diag}(1,3)$. Pairing that local matrix
with the identity modulo three gives $\operatorname{diag}(1,7)$
modulo twelve, which has excluded trace eight.

\begin{example}\label{ex-admissibility}
There is a maximal missing trace group of genus one for which
$d=6$ and $\widehat G$ fails the admissibility condition of
\cite[Prop.~3.4]{JV}. Its level $36$ is the least possible for such
a failure, since $d$ must have two distinct prime divisors and $d\mid s$.
\end{example}
\begin{proof}
In $\GL(\F_3)$ let $T$ be the nonsplit torus of matrices
$\left(\begin{smallmatrix}a&-b\\ b&a\end{smallmatrix}\right)$
with $(a,b)\ne (0,0)$, and put
$N=T\rtimes\langle\operatorname{diag}(1,-1)\rangle$.
Let $\eta$ be the sign with kernel $T$, and let $e$ denote the
determinant in $\F_3^\times$ viewed as $\{\pm1\}$. Fix an isomorphism
$\chi:A_3\to\{1,4,7\}\subset R_9^\times$, with $A_3\subseteq
\GL(\F_2)$. Use Chinese remainder coordinates
$(X,Y)\in\GL(R_4)\times\GL(R_9)$ and write $(x,y)$ for their
reductions modulo two and three. Define $G$ by the conditions
\[
 (x,y)\in A_3\times N,\qquad
 \det X\equiv\eta(y)e(y)\pmod4,\qquad
 \det Y\equiv e(y)\chi(x)\pmod9.
\]
The determinant is full, because $e$ and $\eta$ can be prescribed
independently, $\chi$ is onto, and matrices lift with any compatible
determinant. We have $G(6)=A_3\times N$, of full inverse-image level
six. At determinant one the conditions become
$x=\id$ and $y\in T^1=\ker(e|_T)$, giving $s=6$.
The level is $M=36$, since changing either determinant in the last
layer while fixing the reductions violates a defining condition.

For a given trace modulo four, an odd trace allows either determinant
with $x$ a three-cycle. An even trace forces $x=\id$ and
$\tr X\equiv1+\det X\bmod4$. For trace zero modulo three,
$N\setminus T$ supplies nonscalar matrices of either determinant.
For a nonzero trace modulo three, $y$ must be in $T$, where $a$ is fixed
and nonzero. Taking $b\ne0$ gives determinant $-1$ and a nonscalar
matrix, whereas $b=0$ gives determinant one and a scalar $a\id$.
All nonscalar choices allow every lift of the trace at fixed determinant.
Thus a restriction only arises when $\tr X\equiv2\bmod4$ and
$\tr Y\not\equiv0\bmod3$. Then $y=a\id$, $\det Y=1$ modulo nine,
and $\tr Y\equiv2a\bmod9$ for $a=\pm1$. The omissions are exactly
$10,14,22,26$ modulo $36$. Yet every trace modulo six is represented
in $G(6)$ by a matrix nonscalar modulo three.

For maximality, the ambient group maps onto
\[
 \GL(\F_2)\times\GL(\F_3)\times R_4^\times\times\{1,4,7\},
 \qquad (X,Y)\mapsto(x,y,\det X,\det Y/e(y)).
\]
Its kernel lies in $G(36)$, which maps to the graph of
$(x,y)\mapsto(\eta(y)e(y),\chi(x))$.
If an overgroup of the graph meets the last two factors nontrivially,
it contains one of them by coprimality. Dropping either determinant
condition permits every trace by the preceding choices. Indeed,
dropping the first permits a nonscalar $y$ in every trace class,
and dropping the second allows any lift of the trace of $y$.

Otherwise the overgroup is itself a graph. An odd permutation in
its projection at two conjugates $A_3$ by inversion, contradicting
extension of $\chi$ to an abelian target. With no such permutation,
a strict enlargement must project at three onto $\GL(\F_3)$,
since $N$ has index three. The projected group then contains
$\{\id\}\times\GL(\F_3)$ by multiplication by $A_3\times\{\id\}$.
But $\eta e$ cannot extend to $\GL(\F_3)$. It is nontrivial on
a determinant-one element outside $T$ in $N$, while a sign
on $\GL(\F_3)$ kills $\SL(\F_3)$, generated by transvections of
order three. This proves maximality.

The example cannot contain the image of an elliptic curve over $\Q$. Complex conjugation would have trace zero and determinant $-1$. Then $e=-1$ and $\eta=1$, so $y\in T$ with $a=0$, forcing $\det y=b^2=1$. The published maximality condition \cite[(5)]{JV} does not require such a realization.

Finally $\{\id\}\times T^1$ contains $-\id$ and has index $36$
in $\SL(R_6)$. There are no elliptic points, by reduction modulo
two. Every cusp has width six, since a nontrivial power of the
translation modulo two cannot lie in the first factor, and $T^1$
has order four, prime to three. There are six cusps, so the genus
is $1+36/12-6/2=1$.
\end{proof}

The construction with upper triangular component at seven in
\texttt{examples/large\_example.py} has $M=16380$, $s=2730$ and genus $7969$.
There each trace modulo $s$ has a representative nonscalar at two
and a possibly different representative nonscalar at three.
Even a separate admissibility assertion for each prime would fail.
Neither example contributes to the genus-zero count.

%% file: census.tex
\section{The genus-zero census}\label{census}
Write $S=G\cap\SL(\Zh)$ and $T=\langle S,-\id\rangle$. By genus we mean the genus of the compactified modular curve for $T$, equivalently the genus after adjoining $-\id$ to $G$. We use the classification of congruence subgroups in \cite{CP}, including its genus-zero tables, as an input.

\begin{theorem}\label{groups}
Up to $\GL(\Zh)$-conjugacy there are exactly $52$ maximal missing trace groups of genus zero and full determinant. Generators are given in Appendix~\ref{generators}. The counts by exact level are as follows. The middle row counts groups missing a trace at $M$ but at no proper divisor, before the final overgroup test.
\begin{center}
\small
\begin{tabular}{@{}lrrrrrrrrrrrrr@{}}
\toprule
$M$&2&3&4&5&6&7&8&9&10&12&14&28&Total\\
\midrule
First omission&2&3&2&6&6&6&2&5&7&9&16&9&73\\
Maximal&1&2&1&4&4&6&2&5&5&5&12&5&52\\
\bottomrule
\end{tabular}
\end{center}
\end{theorem}

The proof is computational. We describe the reductions, the finite tests and the intermediate counts. Our search uses neither the output groups of \cite{V,JV} nor the admissibility test of \cite[Prop.~3.4]{JV} as a filter. We use only the square bound from Section~\ref{lifting}. Indeed Lemma~\ref{lift} alone shows that the full inverse image of $G(s^2)$ has the same trace set as $G$. Maximality forces equality. This bound also applies to every first omission in the middle row. At exact level $M$ the adelic trace set is periodic modulo $M$, by diagonal adjustment at supported primes and companion matrices elsewhere. A set periodic modulo $M$ and $s^2$ is periodic modulo $\gcd(M,s^2)$, since the two additive ideals sum to this ideal. A missing trace at $M$ would therefore be missing at this divisor, which forces $M\mid s^2$ for a first omission.

For the first row of the introductory table we also group the
$52$ representatives after adjoining $-\id$. For each resulting
group $P$ we reduce to the least divisor of $M$ at which the index
is unchanged. At equal level and index we test conjugacy by checking
the images of the generators. It suffices to try one element of
each left coset of the source group, since right multiplication by
a member of that group leaves its conjugate unchanged. The test
gives $27$ conjugacy classes of $P$.

\subsection{Projective groups and sign choices}
Let $n$ be the level of $T$ in $\SL(\Zh)$. We have $n\mid s$. For each row of \cite{CP}, adjoin $-\id$ to the listed generators at level $n$. The left actions on cosets of
\[
 J_0=\begin{pmatrix}0&-1\\1&0\end{pmatrix},\qquad
 U_0=\begin{pmatrix}1&1\\0&1\end{pmatrix}
\]
give permutations $a,b$. The cycles of $b$ give the cusp widths. The fixed points of $a,ab$ give the elliptic point counts at orders two and three. With $c$ denoting the number of cycles and $\mu$ the index, the genus-zero test is
$c(a)+c(ab)+c(b)=\mu+2$ by Riemann--Hurwitz. We check these invariants and the minimal level. For a subgroup $X$ modulo $m$ of an ambient group $B$ equal to $\SL$ or $\GL$, the inverse image descends to $m/p$ precisely when
\[
 |X|\cdot|B(R_{m/p})|=|X(m/p)|\cdot |B(R_m)|.
\]
Testing primes $p\mid m$ suffices, by divisibility of the minimal level.

Of the 121 rows, 11 represent a pair of distinct special-linear conjugacy classes related by $\operatorname{diag}(-1,1)$. We test the reflected groups, separate all classes by conjugation and count subgroup orbits by normalizer indices. This recovers 132 projective classes comprising 1,116 subgroups. For the finer check of whether any two rows merge under $\GL(R_n)$, we use the special-linear coset representatives multiplied on the left by $\operatorname{diag}(u,1)$ for each unit $u$. No two different rows merge. In these tests a conjugator need only be tried once per left coset of the source subgroup, since right multiplication by the subgroup leaves the conjugate unchanged.

Either $S=T$, or $S$ is the kernel of a continuous sign character of $T$ taking $-\id$ to $-1$. We include a justification of $s\mid 2n$ in this situation, cf.~\cite[Lemma~2.1]{JM} and \cite[Prop.~2.1]{JV}. Such a character kills the odd local principal kernels in $K_n$ since these are pro-$p$ at odd $p\mid n$. At odd $p\nmid n$ the two unipotent subgroups generating $\SL(\Z_p)$ are pro-$p$ as well. At $2\nmid n$ a sign on $\SL(\Z_2)$ is determined by its value on one elementary transvection with entry one. Indeed the two root subgroups are conjugate, topologically generated by the corresponding transvections, and generate $\SL(\Z_2)$ by elimination. The nontrivial choice is realized modulo two.

For $b=v_2(n)>0$, let $K(j)$ be the principal kernel at $2^j$ in $\SL(\Z_2)$. Its quotient by $K(j+1)$ consists of the trace-zero matrices over $\F_2$ via $\id+2^jX\mapsto X$. Surjectivity follows by correcting the determinant in the next layer. For $j\ge2$, squaring induces the identity from this layer to the next. For $j=1$ it induces the function $X\mapsto X+X^2$, whose values span the next layer by taking $E_{12},E_{21},E_{12}+E_{21}$. Successive approximation and continuity show that every sign on $K(b)$ kills $K(b+1)$. This proves the assertion at all primes, so $s=n$ or $2n$.

At $2n$ we lift the generators of $T(n)$ with determinant one and include the two elementary transvections of entry $n$. For even $n$ we also include $(1+n)\id$. These generate the full inverse image by the trace-zero description for even $n$ and the Chinese remainder theorem for odd $n$. Assign a generator-parity vector over $\F_2$ to one word for each group element. For every edge $x\to xg_i$ impose the linear relation that the signs differ by the assigned sign of $g_i$. These relations suffice by induction on words. For each valid sign $\chi$, the map $x\mapsto\chi(x)x$ projects onto its kernel. We identify kernels using the full normalizer of $T(2n)$, since every conjugation of kernels conjugates their groups obtained by adjoining $-\id$. The normalizer of the full inverse image of $T(n)$ is the inverse image of its normalizer, by surjectivity of reduction. This accounts for all changes of basis, including those trivial modulo $n$.

This gives 198 signs excluding $-\id$ and 157 orbits. With the 121 original groups there are 278 possibilities for $S$, at 31 distinct levels. In 11 cases the normalizer lacks full determinant. We retain their zero counts in the calculation. The arithmetic range $s\in\{n,2n\}$, $s\mid M\mid s^2$ comprises 215 pairs from 39 possible $s$ before any exclusions.

\subsection{Full determinant by sections}
Put $N=N_{\GL(R_s)}(S(s))$ and $Q_s=N/S(s)$. For $s\mid m\mid s^2$ every group determined modulo $m$ with special part $S$ and full determinant has the form
\begin{equation}\label{sect}
 \{x\in\GL(\Zh):\rho_s(x)\in N,\ \rho_s(x)S(s)=\theta(\rho_m(\det x))\},
 \qquad
 \theta:R_m^\times\longrightarrow Q_s ,
\end{equation}
where $\theta$ is a homomorphism satisfying $\det\theta(u)=u\bmod s$.

Indeed, any two matrices in $G(m)$ of the same determinant differ by an element of the reduction of $S$. To see this, lift their quotient and correct its determinant by multiplying one row by a unit congruent to one modulo $m$. This defines $\theta$ and proves the inclusion in \eqref{sect}. Conversely, given $x$ on the right, first choose an element of $G$ matching its determinant modulo $m$, then adjust by a diagonal matrix in the principal kernel to match its exact determinant. Their quotient is in $S$ by the reduction at $s$. For any compatible homomorphism the displayed set is a subgroup with determinant-one part exactly $S$. Every determinant occurs since a lift of a coset representative can be rescaled on one row by a unit congruent to one modulo $s$. Two such groups with fixed $S$ are conjugate precisely for sections related by simultaneous conjugation by $Q_s$. Indeed the conjugator must normalize $S$, and any element of $N$ lifts to such a conjugator.

Use $m=s^2$ once for each $S$. For $s>1$, put $d=\operatorname{ord}\theta(1+s)$. Then the exact level is $sd$. The kernel of unit reduction from $s^2$ to $s$ is cyclic of order $s$, with $1+s$ corresponding to $1\in R_s$. Thus $\theta$ factors through level $sd$. Conversely, if the group descends to $se$ with $e\mid s$, the diagonal matrices congruent to the identity there force $\theta$ to kill the kernel of unit reduction to $se$. Hence $d\mid e$. For $s=1$ we take just the full group.

For each odd prime power use an element of full unit order, and at powers of two use the nontrivial generators among $-1,5$ (only $-1$ modulo four). Extend each by one at the other primes. Verify that the products in the stated order ranges give every unit exactly once. Try every tuple with prescribed determinants, orders dividing the respective generator orders and pairwise commuting images. Keep one tuple per full $Q_s$-orbit. Of 103,113 tuples with compatible determinants, 87,900 fail the order tests and 8,556 more fail commutation. This gives 6,657 sections and 3,209 conjugacy classes.

\subsection{Trace and overgroup tests}
For each $u\in R_{sd}^\times$ and $h$ in the corresponding coset modulo $s$, take integral representatives and set
\[
 c=\gcd(d,h_{12},h_{21},h_{11}-h_{22}).
\]
The traces in this fiber are exactly the progression modulo $sd$ with step $sc$ and initial term
\[
 \tr h+s\,h_{11}^{-1}\frac{u-\det h}{s}\pmod{sc}.
\]
Here the inverse is modulo $c$, and the second term is omitted for $c=1$. For $c>1$, $h$ is scalar with unit scalar modulo $c$. Expanding $\det(h+sX)$ modulo $sc$ forces the displayed trace congruence. For a finite count, write $X=\left(\begin{smallmatrix}x&y\\z&\tau-x\end{smallmatrix}\right)$ modulo $d$. The determinant equation is
\[
 (h_{22}-h_{11})x-h_{21}y-h_{12}z
 \equiv (u-\det h)/s-h_{11}\tau\pmod d.
\]
The image on the left is the ideal generated by $c$ and has size $d/c$. Thus every permitted $\tau$ gives exactly $d^2c$ lifts. This also proves sufficiency independently of Lemma~\ref{lift}.

There are 338 full-trace classes and 2,871 missing a trace. In 2,798 cases an omission already occurs modulo $M/p$ for some $p\mid M$, so a strict overgroup still omits a trace. Of particular interest are the only six classes for which $M/s$ has more than one distinct prime factor. Both classes at $(6,36)$ omit $8\bmod12$. All four at $(12,72)$ have full trace.

For each of the remaining 73 groups $X=G(M)$, decompose $\GL(R_M)$ into left cosets $zX$. For every outside coset generate $\langle X,z\rangle$ by traversing the orbit of the identity coset $X$ under left multiplication by the generators of $\langle X,z\rangle$, accumulating the union of their trace sets. The trace decision can stop once all residues occur. For the recorded orbit sizes we finish the full traversal. An overgroup containing any element of $zX$ contains $z$, and every adelic overgroup contains the principal kernel at $M$. This accounts for all strict overgroups. Among 3,121 outside cosets, 63 give deficient overgroups, excluding 21 classes. The 52 survivors are pairwise nonconjugate by a further direct conjugator test. Comparing the frozen list with the printed generators gives exactly one match per row in both directions. This proves Theorem~\ref{groups} subject to the stated input and finite calculations.

\subsection{Checks independent of the pruning rule}
A second program counts the signs using the quotient by the subgroup generated by squares, counts normalizing right cosets by determinant, and regenerates unit presentations separately at each modulus. When adding a new unit, it uses its first power in the preceding subgroup as the defining relation, together with commutation. For every one of the 1,258 pairs $(S,m)$, the count equals the sum of the sizes of the disjoint section orbits whose exact levels divide $m$. A C++ program closes the generators at the exact levels and checks determinant, both levels and all trace sets, visiting 20,008,059 group elements with multiplicity. Another scans all ambient matrices at the 73 first omissions, constructs right cosets and completes each overgroup orbit even when the trace set fills early. It agrees on the number of deficient cosets for every group.

The eight survivors with $s<M$ have $(s,M)=(4,8),(6,12),(14,28)$ with multiplicities $2,2,4$. For each, the inverse image of $G(s)$ has exact level $s$, full trace, and a trace residue whose entire fiber is scalar modulo every prime dividing $M/s$. Thus the admissibility test of \cite[Prop.~3.4]{JV} holds on the required list here. This agrees with Proposition~\ref{prop-weak-admissibility}, since $M/s=2$ in each case. Example~\ref{ex-admissibility} explains why we avoid the general filter. On all 52 groups $s d_G=L$, and in 30 cases $L=M$. The unbounded improvements of Theorem~\ref{products} concern a separate family.

\subsection{Independent finite searches and exact comparison}\label{reruns}
Two further implementations use the same external projective tables.
Run A uses the square bound. Run B uses a separate normalizer bound.
For clarity, let $K$ be the determinant kernel of $Q_s$ from
\eqref{sect}, and put $k=|K|$. The following argument gives the bound
used by B without assuming the square bound. If $p\mid M$ but
$p\nmid s$, the full isolated special-linear group at $p$ is contained
in $G$. Maximality supplies every trace away from $p$ modulo the
prime-to-$p$ part of $M$. At $p$ a companion matrix of the required
trace and original determinant then gives every trace, a contradiction.
The determinant-to-coset construction in \eqref{sect} works also at
$m=M$ without a bound on the ratio. For $p^a\Vert s$ put
$b=v_p(k)$. The local principal units at depth $a$ map to a $p$-group
in $K$, killed by $p^b$. Taking $p^b$th powers maps this unit group
onto the one at depth $a+b$ for odd $p$ or $a\ge2$, by the unit
calculation in Section~\ref{descent} in each finite quotient.
At $p=2$, $a=1$ and $b>0$, start at depth two instead.
If $b=0$ the image is trivial. Hence $M$ divides
\[
 \prod_{p^a\Vert s}p^{a+v_p(k)+[p=2,\,a=1,\,2\mid k]} .
\]
Here the bracket is one if all three conditions hold and zero otherwise. Indeed the map from units to $Q_s$ factors through that modulus,
which is a multiple of $s$, so the group is determined there.

Of $278$ special-linear branches in B, $11$ fail full determinant,
five have no choices respecting the unit orders, and five have no
commuting tuple. The other branches give $7{,}993$ maps in $3{,}715$
orbits. For the $3{,}209$ orbits with $M\mid s^2$ explicit
conjugators match the entire search above in both directions.
The other $506$ classes include $298$ with every trace. For each of
the remaining $208$ a trace is missing already modulo
$\gcd(M,s^2)<M$. This is also forced by Lemma~\ref{lift}, since the
adelic trace set is periodic modulo both $M$ and $s^2$ and thus
modulo their greatest common divisor.

For each of the $73$ first omissions both runs also enumerated
the full lattice of overgroups. Run A successively adjoins outside
coset representatives, closing each enlargement by its right action
on the cosets. Every target is reached by adjoining elements inside it.
Run B uses invariant equivalences. More precisely,
a subgroup $Y$ containing $X$ gives the invariant equivalence relation
$gX\sim hX$ if $gY=hY$. Conversely the stabilizer of the identity
block of an invariant equivalence contains $X$ and is the union of
that block's cosets. Starting with equality, merge the identity class
with another class and close under all ambient generators, trying all
choices at each step. Every target relation is reached by merging
inside it until no further merger is required. Transporting the blocks
by the comparison conjugators and inverting right cosets to left cosets
matches all $408$ strict overgroups with candidate multiplicity.
Exactly $30$ omit traces, accounting for the same $21$ rejections.
The files in \texttt{comparison/} give the transporters, the projected
trace sets and the correspondence of individual blocks.

\subsection{Reconstruction of the projective input}
As an additional check, one can reconstruct the genus-zero rows
without using the table of generators. The search is implemented
in \texttt{examples/rebuild.cpp}. For a projective congruence subgroup of genus
zero and index $\mu$, its level $n$ satisfies $n\le\mu$ and its
prime divisors are at most $13$ by
\cite[(1.3)--(1.4) with initial level one, Thm.~2.3(iii)]{Cox}.
Complex gonality is one, so $7\mu/800\le1$ by
\cite[Thm.~0.1]{Abr}. This leaves $67$ levels through $114$.
Every projection has genus zero, by the map of compact curves and
Riemann--Hurwitz. At a prime enumerate subgroups upward from the
center. At a squarefree composite level $mp$, project to the two
factors. A subgroup with images $D,E$ and intersection $C$ with the
second factor is specified by a surjection $D\to E/C$ with
$C\triangleleft E$. At $p^2\mid n$, project to $n/p$. The last
kernel is the additive space of trace-zero matrices over $\F_p$.
Enumerate its invariant proper subspaces and lifts of generators
of the projected subgroup modulo each such subspace. Require the
generated group to have precisely that kernel, to contain the
global sign and to have exact level and genus as required.
The file \texttt{examples/reconstruction.txt} justifies the
pruning steps, including the small-prime cases.
Conjugation in both directions identifies all $132$ classes, without
using the cusp or elliptic signatures as filters.

There is also a shorter maximality test once all first omissions are
known. Every strict deficient overgroup of a first omission has
level dividing $M$, hence exactly $M$ by fullness at proper divisors.
It too has genus zero and full determinant and is a first omission.
Test all ordered pairs among the $73$ at common level with strict
index divisibility. For the target $Y$, try representatives in
$(Y\cap\SL(R_M))\backslash\SL(R_M)$, which suffice by full
determinant. Of $130$ candidate pairs, $28$ admit containment,
with $21$ distinct sources. The $28$ count ordered pairs of classes.
The $30$ above count actual deficient overgroups of chosen sources.

%% file: arithmetic.tex
\section{Rational curves and twist classes}\label{arith}
For a label $r=(m,i,k)$ in Appendix~\ref{generators}, let $G_r$ denote the given subgroup modulo $m$ and $H_r=\langle G_r,-\id\rangle$. Write $U=\mathbb P^1_{\Q}\setminus\{0,1728,\infty\}$ on the $j$-line. Set
\[
 u(j)=\frac{108j}{1728-j},\qquad
 E_{j,D}:\quad D y^2=x^3+u(j)x+4u(j).
\]
The invariant is $1728u/(u+108)=j$. For $j\in U(\Q)$ all curves over $\Q$ of this invariant have this form up to isomorphism, with $D$ unique up to squares, since the geometric automorphism group has order two.

\begin{theorem}\label{ariththm}
Let $E/\Q$ have $j(E)\in U(\Q)$. For $(8,2,1)$ and $(9,5,1)$ even the smooth projective modular curves for $H_r$ have no rational points. For each of the other 50 labels the following are equivalent.
\begin{enumerate}
\item In some basis the Galois image on $E[m]$ is contained in $G_r$.
\item There is $t\in\mathbb P^1(\Q)$ with $j_r(t)\in U(\Q)$ such that $E\simeq_{\Q}E_{j_r(t),D}$, where $D$ is arbitrary in $\Q^\times$ for the 12 free rows, and has square class $d_r(t)$ for the other 38 rows.
\end{enumerate}
The functions and the rule at infinity are in Appendix~\ref{formulas}.
\end{theorem}

Since the groups are inverse images at $m$, this gives the adelic containment criterion. Different rows can describe the same curve. Membership is a union of conditions and does not imply equality of images. Nothing here classifies every curve for which a given integer trace occurs at most finitely often. Invariants $0$ and $1728$ have extra automorphisms and are outside this theorem, as in \cite[Thm.~1.5]{JV}. Proposition~\ref{prop-special} treats them separately.

\subsection{Frames, rational points and the two exclusions}
Over $U$ use the family $E_{j,1}$. Ordered bases $\lambda:R_m^2\to E_{j,1}[m]$ form a finite \'etale torsor $\mathcal B$ for $B_m=\GL(R_m)$ with right action by composition. The quotient $Y=\mathcal B/H_r$ is a cover of degree $d=[B_m:H_r]$. It is the ordinary modular cover away from the special fibers. Indeed isomorphisms from a geometric curve to this model differ only by sign, and that sign acts trivially on the quotient. For example, if $\sigma\lambda=\lambda A_\sigma$ then $\lambda zH_r$ is fixed precisely when $z^{-1}A_\sigma z\in H_r$. Over $\mathbb C$ the action on cosets follows from uniformization. For $\gamma=\left(\begin{smallmatrix}a&b\\ c&d\end{smallmatrix}\right)$ of determinant one, multiplication by $c\tau+d$ identifies the lattice at $\gamma\tau$ with that at $\tau$. In the ordered basis $(1/m,\tau/m)$ its matrix on torsion is $\left(\begin{smallmatrix}d&b\\ c&a\end{smallmatrix}\right)$. Paths to translates can avoid the discrete elliptic locus. Signs from the model disappear modulo $H_r$. The matrices for $J_0,U_0$ are unchanged, and reversing composition conjugates their product. Thus the usual special-linear action gives the monodromy and the stated cycle types. Compare \cite[Rem.~2.5, Prop.~2.6]{SZ}. It is transitive by full determinant and surjectivity of reduction on $\SL$. In particular the smooth compactification is geometrically connected and has the genus used in Section~\ref{census}.

A rational point of $Y$ over $j$ is a Galois-stable $H_r$-orbit of bases. The corresponding image is in $H_r$ in any basis of that orbit. A quadratic twist multiplies this representation by the central quadratic character and preserves the $H_r$-orbit. If $-\id\in G_r$, no further condition is needed. Otherwise $G_r$ is normal of index two in $H_r$. The fiber of $\mathcal B/G_r\to Y$ at the rational point is a quadratic torsor. Its character records the image in $H_r/G_r$. Twisting by $D$ gives containment in $G_r$ in a basis from this orbit exactly when the twisting character equals this character, since $-\id$ represents its nontrivial element. For containment up to any change of basis one takes the union over rational $H_r$-orbits. The double cover here records the sign for the fixed family. Forgetting that choice of sign gives the coarse modular curve.

For a real elliptic curve, complex conjugation is an orientation-reversing
involution on integral homology. Its eigenvalues are $1,-1$. Reduction
modulo $m$ gives its action on torsion, so this action must have trace
zero and determinant $-1$. In each of the following two groups close
the printed generators together with $-\id$ under multiplication.
Among the elements of $H_r$ of determinant $-1$ the traces are as
follows, with superscripts giving multiplicities.
\[
\begin{array}{c|r|r|l}
 r&|H_r|&\text{fiber size}&\text{traces}\\\hline
 (8,2,1)&192&48&1^8,3^8,4^{16},5^8,7^8\\
 (9,5,1)&216&36&4^{18},5^{18}
\end{array}
\]
Neither contains trace zero. Thus neither cover has real points over
$U$. A real point on the smooth projective genus-zero compactification
would make it a projective line over $\mathbb R$ by Riemann--Roch,
giving infinitely many real points outside the exceptional fibers.
This excludes real points everywhere and in particular rational
points, including cusps.

For $(2,1,1)$ the group is the full stabilizer of a nonzero vector, so the condition is a rational point of order two. Translation gives $y^2=x^3+a x^2+b x$ with $b(a^2-4b)\ne0$. With $t=(a^2-4b)/b$ the invariant is $256(t+1)^3/t$. Conversely take $a=b=t+4$. The exceptional value $t=-4$ gives $1728$ and infinity is a pole. Twisting preserves the rational root. The parameter is unchanged under rescaling a model with its marked root at zero. For $a\ne0$ the change $(x,y)\mapsto(v^2x,v^3y)$ with $v^2=a/b$ gives the indicated representative over the algebraic closure. Thus $t$ gives the coordinate on the quotient with a marked root. Alternatively its degree over $j$ is three, equal to the index, so the nonconstant map from that quotient to the parameter line has degree one.

\subsection{A uniform resolvent for the other 49 rows}\label{resolvent}
Here is an algebraic construction that identifies the cover and its twist simultaneously. First work over the two-variable short equation
\[
 y^2=x^3+A x+B,\qquad \Delta=-16(4A^3+27B^2)\ne0.
\]
For a nonzero marked torsion point $P$ of order $e$ put
\[
 L(P)=-\frac1e\sum_{i=1}^{e-2}\lambda_0(iP,P),\qquad \ell(P)=2m L(P),
\]
where $\lambda_0$ is chord slope, using the tangent for $i=1$. The empty sum is zero. No vertical line occurs. Each expression is regular on the frame space, odd in $P$, and has weight one under $(x,y)\mapsto (v^2x,v^3 y)$. We recall the series computation below, cf.~\cite[Cor.~2.6, Cor.~3.13, Def.~4.1 and Rem.~4.2]{KM}. Our $2\pi iL(P)$ has the opposite sign to the individual $\lambda_P$ there in lattice coordinates.

Use the integers $h,k_0$ in Appendix~\ref{generators}. Start with the multiset $V_0$ consisting of $h-1$ copies of the first standard column and one of the second, except that for $h=1$ use the first column alone. Use the orbit
\[
 \mathcal O=\{(g V_0,k_0\det g\bmod m):g\in G_r\}.
\]
Each distinct pair is counted once, retaining multiplicities within its multiset. For the Weil pairing $e(\lambda)$ of the two basis vectors, put
\[
 F(\lambda)=\sum_{(V,k')\in\mathcal O} e(\lambda)^{k'}
                     \prod_{v\in V}\ell(\lambda(v)).
\]
Choose the convention for the pairing which gives $\exp(2\pi i/m)$ on the ordered lattice basis $(1/m,\tau/m)$. The determinant rule for the pairing makes $F$ invariant under $G_r$. If $-\id\in G_r$ we use even $h$ and $(W,w)=(F,h)$. Otherwise we use odd $h$ and $(W,w)=(F^2,2h)$. In either case $W$ is invariant under $H_r$, of weight $w$. Form the monic polynomial
\[
 \mathcal P(A,B,Z)=\prod_{aH_r\in B_m/H_r}\bigl(Z-W(\lambda a)\bigr).
\]
Its coefficients and the power sums of its roots descend to $\Q[A,B,1/\Delta]$ by invariance under all basis changes. The coefficient of $Z^{d-i}$ and the $i$th power sum have weight $wi$ with $A,B$ of weights four and six.

\subsection{Exact recovery from a bounded series}\label{series}
Use the lattice $\Lambda=\Z+\Z\tau$ with $\operatorname{Im}\tau>0$ and normalized coordinates $\wp/(2\pi i)^2$, $\wp'/[2(2\pi i)^3]$. Thus $A=-E_4/48$, $B=E_6/864$ with $E_4=1+240\sum_{n\ge1}\sigma_3(n)q^n$, $E_6=1-504\sum_{n\ge1}\sigma_5(n)q^n$, $q=e^{2\pi i\tau}$. Set $z=e^{2\pi i\tau/m}$ and $\xi=e^{2\pi i/m}$. At $P$ given by $v=(a+b\tau)/m$, $0\le a,b<m$, one has
\[
 L(P)=\frac{\zeta_\Lambda(v)-\eta_1 v}{2\pi i}+\frac bm ,
\]
where $\eta_1$ is the zeta quasi-period for 1. Indeed, extend the last term to the real coordinate of $\tau$ in the lattice expression for $v$. The Legendre relation makes the expression periodic. The zeta addition formula gives the chord slope as its value at the sum minus its values at the two summands. Telescoping from $P$ to $(e-1)P=-P$ gives the defining sum. With $X=\xi^a z^b$, the zeta Fourier formula \cite[23.8.2]{DLMF} gives
\[
 \ell(P)=2b+m\frac{X+1}{X-1}
       +2m\sum_{\nu\ge1}(X^{-\nu}-X^\nu)\frac{q^\nu}{1-q^\nu}.
\]
Here $2\omega_1=1$, $2\omega_3=\tau$, our $q$ is the square of the nome in that formula, and our $\eta_1$ is the full quasi-period. The strip $0\le b<m$ ensures convergence. Expanding the geometric series gives
\begin{align*}
 \ell(P)&=c_{a,b}+2m\sum_{\nu\ge1}
 \left(\sum_{\substack{i>0\\ i\equiv-b\bmod m}}\xi^{-a\nu} z^{i\nu}
 -\sum_{\substack{i>0\\ i\equiv b\bmod m}}\xi^{a\nu} z^{i\nu}\right),\\
 c_{a,b}&=\begin{cases}2b-m& b>0,\\
 m(\xi^a+1)/(\xi^a-1)& b=0.\end{cases}
\end{align*}
In particular every basis gives bounded series at the cusp.

The coefficients and power sums above are polynomials in $A,B$. Indeed, if a positive power of $\Delta$ remained in a reduced denominator, boundedness and $\Delta=q+O(q^2)$ force the homogeneous numerator to vanish at $(-1/48,1/864)$. Scaling then forces it to vanish on the dense nonzero orbit of the irreducible curve $4A^3+27B^2=0$, contradicting cancellation. A triangular basis in weight $l$ is
\[
 A^\alpha B^\beta \Delta^j,\qquad
 4\alpha+6\beta+12j=l,\quad \alpha,j\ge0,\quad\beta\in\{0,1\}.
\]
Reduction of $B^2$ proves spanning, and the leading powers $q^j$ are distinct with nonzero coefficients. Thus terms through $q^{\lfloor l/12\rfloor}$ suffice to recover a polynomial, including when the basis is empty.

The program computes the first $d$ power sums exactly over the cyclotomic field, retaining one additional integral coefficient at each weight as a check. Every coset has a determinant-one representative. Left multiplication by $U_0$ replaces $z$ by $\xi z$, so integral powers of $q$ may be accumulated once per orbit with multiplicity its length. If $s_i$ is the $i$th power sum and $c_i$ the coefficient of $Z^{d-i}$, Newton's identities give $i c_i=-\sum_{l=1}^i c_{i-l}s_l$ with $c_0=1$. Specialization then gives
\[
 P(u,Z)=\mathcal P(u,4u,Z)=\sum_{i=0}^d p_i(u)Z^{d-i},\qquad p_0=1.
\]
These series calculations use the proven weight bound. Separately, direct multiplication over all cosets modulo 2521 checks 171,199 coefficients. This last comparison is a diagnostic only.

\subsection{Identifying the function fields}\label{ident}
Write the proposed map as $j_r(t)=J(t)/K(t)$ in lowest terms. In every row $\max(\deg J,\deg K)=d$. Set $B_0=1728K-J$, $a_0=\lceil w/4\rceil$, $V=B_0^{a_0}$. Since $\deg p_i\le wi/4$, the expression
\[
 C(t,X)=V^d P(108J/B_0,X/V)
\]
is polynomial. The certificate for each row consists of a rational $t_0$, a nonzero polynomial $H_0$ of degree at most $a_0d$, and, when the sign matters, a pair of nonzero polynomials $p,r_0$. These are found by lifting a simple rational root at $t_0$ by Newton iteration. We check the following statements by exact arithmetic, independently of how the root was found.
\begin{enumerate}
\item $C(t,H_0(t))=0$ identically and $(JKB_0)(t_0)\ne0$.
\item $C(t_0,X)$ and $J(t)K(t_0)-K(t)J(t_0)$ are squarefree of degree $d$ in their respective variables.
\item The second polynomial in item 2 has a gcd of degree one with $H_0(t)V(t_0)-V(t)H_0(t_0)$.
\item For a prescribed twist $d_r=f/g$, one has
$H_0 g r_0^2=V f p^2$.
\end{enumerate}

Put $R=H_0/V$. Replacing $t_0$ by an indeterminate $T$, the gcd in item 3 is divisible by $t-T$. Its degree cannot exceed one. Indeed, in the quotient by the first polynomial, the kernel dimension of multiplication by the second equals the gcd degree. The first polynomial retains its full degree at $t_0$, so the multiplication matrix is regular there and its rank can only decrease on specialization. Consequently $\Q(j_r,R)=\Q(t)$, since in characteristic zero the generic common fiber has exactly one point. Equivalently the minimal polynomial of $T$ over the field of the two values divides the two cross-products and therefore has degree one.

It follows that the root $R$ has degree $d$ over $\Q(j_r)$. The monic degree-$d$ resolvent is irreducible over $\Q(j)$ and $W$ generates the generic algebra of $Y$. Sending $W$ to $R$ identifies its function field with $\Q(t)$ over $\Q(j)$. By normalization this identifies the entire smooth projective cover with the proposed projective line, even where specialized resolvent roots coincide. For a separate check, the partitions of $d$ from the zeros of $J,1728K-J,K$ including infinity agree in all 50 cases with the cycle lengths of $ab,a,b$ respectively. Their total ramification is $2d-2$.

For odd $h$, the two lifts have opposite values of $F$, generically nonzero. Thus the quadratic algebra over $\Q(t)$ is given by adjoining a square root of $R$, or equivalently of $d_r$, by item 4. This includes the split case. At finite points, repeatedly dividing $fg$ by its gcd with $JKB_0$ leaves a nonzero constant in each row. Thus the prescribed function is a unit throughout the finite allowed locus. At an allowed infinity its valuation is even. Removing a square of a local uniformizer gives the unit in Appendix~\ref{formulas}. The resulting quadratic cover is \'etale there. Finite \'etale covers of a normal curve are determined by their generic algebras, by integral closure. This extends the twist identification through any zero of the auxiliary form $F$. The character argument now proves both directions of Theorem~\ref{ariththm}.

\begin{example}
For $(3,1,1)$ take $h=1,k_0=0$. One obtains
\[
 P(u,Z)=Z^4+288uZ^2+27648uZ-6912u^2,\qquad
 R=36\,d_{3,1,1}.
\]
Here $J=27(t+1)(t+9)^3$, $K=t^3$ and $V=-27(t^2-18t-27)^2$. The certificate uses $t_0=1$ and $H_0=-5832(t+1)(t+9)(t^2-18t-27)$. In this example one can verify all four identities without computing a power series once the displayed resolvent is given.
\end{example}

\paragraph{Specializing the normalization.}
Two exact edge cases explain the use of normalization.
In $(5,1,1)$ the recorded $R$ has a double zero at $t=-1/3$.
Here $j=20480/243$ and the prescribed twist is $79/36$, of
nontrivial class $79$. Evaluating $R$ alone would lose the class.
Conversely, for $(12,4,1)$ at $j=-316368$ the resolvent has
the rational double root $-16924613199683125248/103823$,
but no real parameter exists. The map is positive for all nonzero
real $t$ and has poles at zero and infinity. These calculations
in \texttt{examples/edge\_cases.py} show why a rational root
of a specialized polynomial does not suffice.

%% file: conics.tex
\subsection{The maps on the two conics}\label{conics}
For completeness we give equations over $\Q$ even for the obstructed
curves. Homogenize each conic in a third variable. The displayed
maps extend uniquely on the smooth projective models.
\[
\begin{array}{c|c|c|c}
r&\text{conic}&j&\text{class over the function field}\\\hline
(8,2,1)&a^2+b^2=-2&-64(a+1)^3(a+5)&
 {2(a+1)(a+5)}/{(b(a+4))}\\
(9,5,1)&a^2+3b^2=-3&(8a^3+18a-6)^3&\text{free}
\end{array}
\]
Neither conic has a rational parameter over $\Q$. The first class
is given up to a choice of isomorphism of the cover.

\paragraph{Descent at eight.}
Over $\Q(i)$ the two rows at eight agree, even with their signed
covers. Indeed intersect the two groups $G_r$ with the kernel of
determinant modulo four. Closing the printed generators gives the
same $48$ elements in both cases, and the intersections for $H_r$
likewise coincide, of order $96$. Over $\Q(i)$ the frame torsor
reduces to this determinant kernel by fixing the pairing on
four-torsion. Both quotients may be formed in this reduction since
both groups have full determinant.

In the coordinate $t$ of $(8,1,1)$ the only nonidentity geometric
automorphism over $j$ is $t\mapsto-2/t$. Indeed it must preserve the
two poles $0,\infty$ and the two simple zeros, whose sum is $-10$
and product $-2$. These conditions allow just the indicated involution
besides the identity. The descent relative to the first row is
nontrivial by the real obstruction. Thus conjugation acts on $t$
by that involution. The invariants
\[
 a=(t-2/t)/2,\qquad b=(t+2/t)/(2i)
\]
give the first conic and recover $t=a+ib$. Substitution gives the
stated $j$. For the signed cover write $y^2=d_{8,1,1}(t)$.
This function has simple zeros and changes sign under the
involution. Hence conjugation takes $y$ to $\alpha y$ with
$\alpha=\pm i$. Then $(1+\alpha)y$ is fixed and has square
$2\alpha d_{8,1,1}(t)$. With $\alpha=i$ this gives the displayed
class. The other choice is obtained by replacing $b$ by $-b$,
which preserves $j$. The character is specified on this conic,
without choosing a rational base point.

\paragraph{Descent at nine.}
Here are details of the independent calculation in
\texttt{arithmetic/A9/}. Put $\xi=e^{2\pi i/9}$, $\omega=\xi^3$
and $w=1+2\omega$. On the level-three curve use
\[
 j=27z^3(z^3+8)^3/(z^3-1)^3,\qquad z\sim q^{-1/3}/3.
\]
Indeed the difference from 1728 has numerator
$27(z^6-20z^3-8)^2$. The inverse branch therefore continues
on the upper half-plane, since all ramification away from the cusps
cancels against that of the classical $j$. Translation acts by
$z\mapsto\omega^2z$, and inversion by $z\mapsto(z+2)/(z-1)$.
For the second formula the branch along the positive imaginary axis
reaches $1+\sqrt3$ at $i$ and the indicated involution preserves $j$
and exchanges the local branches there. On the four cusps
$\infty,1,\omega^2,\omega$ these actions are reduction modulo three
on $\infty,0,1,2$, giving the claimed level.

Over $\Q(\xi)$ take
\[
 A^3=3(z-1),\quad B^3=3(z-\omega),\quad C^3=3(z-\omega^2),
 \qquad A,B,C\sim q^{-1/9}.
\]
The degree is $27$ by the three independent cusp valuations.
The four-punctured sphere has free fundamental group of rank three,
so this is geometrically its maximal abelian cover of exponent
three. The level-nine cover has the same description, by the
traceless kernel of reduction from nine to three. The chosen
expansions have coefficients in $\Q(\xi)$, identifying the field
over that ground field by the Fourier convention of \cite[\S2]{SZ}.

In the frame $(\tau/9,1/9)$ of \cite[\S2]{SZ} the action of $g$
of determinant one on functions is by $g^t$ in the modular slash
action, and $[1,0,0,d]$ acts on coefficients by $\xi\mapsto\xi^d$.
Set
$S=[0,1,-1,0]$, $T=[1,0,1,1]$, $D=[1,0,0,2]$. On $(A,B,C)$
the substitutions are
\[
 S:(3/A, -\xi^5(1-\omega)C/A,-\xi^4(1-\omega^2)B/A),
 \qquad T:\xi^{-1}(B,C,A).
\]
Cubing and using the leading terms gives these formulas, with the
phases for $S$ fixed on the imaginary axis as $z\to1^+$, where
the arguments of $B,C$ approach $-\pi/18,\pi/18$.
The diagonal $D$ squares $\xi$ and exchanges $B,C$, fixing $A$.
Conjugate the two printed generators by $[0,1,1,0]$.
They are now $DT^{-1}DST^{-1}D$ and $S^3D^2S$.
On $v=BC/A$ substitution gives $-3/v,v$, respectively, while
on $w$ it gives $-w,w$. Thus
\[
 a=(v-3/v)/2,\qquad b=(v+3/v)/(2w)
\]
are invariant. They satisfy the second conic and recover $v=a+wb$.
Now $v^3-6-27/v^3=3z(z^3+8)/(z^3-1)=8a^3+18a-6$.
The resulting degree $18$ equals the index, proving the identification.
This group contains the scalar sign.

\paragraph{Exceptional fibers.}
In the two rows the degree-two projection to $a$ branches at
$a^2=-2,-3$, respectively. The two geometric points at infinity
are poles of order $4$ and $9$, respectively. The displayed
numerators give the zeros with their orders. The differences from
$1728$ factor as
\[
 -64(a^2+2)(a+4)^2,\qquad
 8(a^2+3)(4a^2+3)^2(4a^3+9a-9).
\]
Together these fibers exhaust the ramification by Riemann--Hurwitz.
At eight the signed class has simple zeros over $a=-1,-5$ and
simple poles at $b=0$ and over $a=-4$. It is a unit at both
points at infinity, with residues $\pm2i$. All eight places of
odd order are therefore over $0$ or $1728$.

%% file: characters.tex
\subsection{Independent checks on sixteen twist labels}\label{relative}
Here is a second way to obtain the relative twists at the even levels
in the following table. Write $\varepsilon_2$ for the permutation
sign on nonzero vectors modulo two, and $\eta_4$ for the determinant
modulo four viewed in $\{\pm1\}$. In each case $x\mapsto\chi(x)x$
is a conjugation-equivariant involutive automorphism of the ambient
group, since $\chi(-\id)=1$. Under this automorphism the group in the
first column becomes conjugate to the full inverse image of the group
in the second column. Each row holds for $k=1,2$. Write
$Z_b=\left(\begin{smallmatrix}0&1\\1&b\end{smallmatrix}\right)$.
\begin{center}\small
\begin{tabular}{@{}lllll@{}}
\toprule
Larger label & Smaller label & $\chi$ & Conjugator & Class of $\chi$ \\
\midrule
$(6,3,k)$ & $(3,1,3-k)$ & $\varepsilon_2$ & $\id$ & $3t$\\
$(10,1,k)$ & $(5,1,k)$ & $\varepsilon_2$ & $\id$ & $tH$\\
$(10,2,k)$ & $(5,2,3-k)$ & $\varepsilon_2$ & $\id$ & $tH$\\
$(14,1,k)$ & $(7,1,3-k)$ & $\varepsilon_2$ & $Z_3$ & $q_1$\\
$(14,2,k)$ & $(7,2,k)$ & $\varepsilon_2$ & $Z_3$ & $q_1$\\
$(14,3,k)$ & $(7,3,3-k)$ & $\varepsilon_2$ & $Z_3$ & $-7rs$\\
$(28,2,k)$ & $(14,6,k)$ & $\eta_4$ & $Z_{11}$ & $-1$\\
$(28,3,k)$ & $(14,7,k)$ & $\eta_4$ & $Z_{11}$ & $-1$\\
\bottomrule
\end{tabular}
\end{center}
For the matrix test, reduce $z\chi(x)xz^{-1}$ to the smaller level
for every printed generator $x$ of the larger group, using the indicated
$z$. All belong to the smaller group. Closing both generator lists by
multiplication gives equal ambient indices, proving equality with the
inverse image. The script
\texttt{examples/rows.py} verifies the calculation. The conjugators lift to the larger modulus.

On $E$ the sign $\varepsilon_2$ is the character of the discriminant
of the two-division cubic, since the Vandermonde product changes by
that sign. For a short equation with coefficients $A,B$ this square
class is $j-1728$ on $U$, since
\[
 (j-1728)(-4A^3-27B^2)=216^2B^2.
\]
The character $\eta_4$ has class $-1$ by the Weil pairing.
Both characters are unchanged by a quadratic twist.
For the last column use the notation of Appendix~\ref{formulas}.
For example
\[
 J_3-1728=27(t^2-18t-27)^2/t^3,\qquad
 j_{7,3}-1728=-7H_3^2/(rs^7).
\]
In the two level-five rows the numerator of $j-1728$, using the
displayed denominator, is $(bQ_i)^2$. In the first two level-seven
rows it is $H_i^2$. These identities follow by expansion.
Multiplying the smaller twist by the last column now gives the
larger twist up to squares, in both directions. In particular the
exchange of the two labels for $(14,3)$ cancels the constant $-7$
in the discriminant class. At an allowed infinity use local units
as in Appendix~\ref{formulas}.

%% file: exceptional.tex
\subsection{The two special invariants}\label{special-invariants}
We give a separate test because extra automorphisms at $j=0,1728$
can identify distinct frames. Write $[x]_n$ for the class of
$x\in\Q^\times$ modulo $n$th powers and suppress brackets on
representatives. At $j=0$ use $y^2=x^3+b$ and put $B_i=[b]_i$.
At $j=1728$ use $y^2=x^3+a x$ and put $A_i=[a]_i$.
Here $b,a\ne0$. Completing the square and removing the quadratic
term give these models. Changes of scale identify their coefficients
modulo sixth and fourth powers, respectively.

\begin{proposition}\label{prop-special}
At the indicated invariant the image is contained in a conjugate of
$G_r$ exactly under the corresponding condition below. A row absent
from a column never occurs there. A comma between row labels assigns
the same test to each.
\end{proposition}
\begin{center}
\small
\renewcommand{\arraystretch}{1.18}
\begin{tabular}{@{}lll@{}}
\toprule
$r$ & $j=0$ & $j=1728$\\
\midrule
$(2,1,1)$ & $B_3=1$ & all\\
$(3,1,1),(6,3,1)$ & $B_2=1$ or $(B_2,B_3)=(-3,2)$ & none\\
$(3,1,2),(6,3,2)$ & $B_2=-3$ or $(B_2,B_3)=(1,2)$ & none\\
$(4,1,1)$ & none & $A_4=1$\\
$(6,1,1)$ & $B_3=4$ & $A_2=3$\\
$(6,2,1)$ & all & none\\
$(9,1,1),(9,2,1)$ & $B_3=2$ & none\\
$(9,3,1)$ & all & none\\
$(9,4,1)$ & $B_3\in\{6,18\}$ & none\\
$(10,3,1)$ & none & $A_2=-5$\\
\bottomrule
\end{tabular}
\end{center}

\begin{proof}
Work over $R=\Q[[z]]$ with field of fractions $K=\Q((z))$.
Use the short equations with coefficients $(z,b)$ and $(a,z)$
respectively. Their discriminants are units. The schemes of frames
modulo $G_r$ over $R$ are finite \'etale, since the torsion orders
are units and the action on frames is free. A rational orbit of the
special fiber lifts uniquely to an $R$-section by Hensel's lemma.
Conversely every $K$-point extends by properness. Thus the containment
test for the special curve is precisely the test for the corresponding
generic curve over $K$. This step keeps the actual frames on a fixed
elliptic curve, even when the automorphism group grows.

The proof of Theorem~\ref{ariththm} on the open set is by identification
of covers and quadratic torsors over $\Q$, so applies over $K$ as well.
The excluded compactifications cannot acquire a $K$-point by properness.
For coefficients $(A,B)$ with $AB\ne0$ the twist in our convention is
$D=B/(4A)$, since $D^2 u=A$ and $4D^3 u=B$. Direct substitution gives
\[
\begin{array}{c|cc}
 j_*&j(z)-j_* &D\\
\hline
 0&256z^3/b^2+O(z^6)&b/(4z)\\
 1728&-11664z^2/a^3+O(z^4)&z/(4a).
\end{array}
\]
A $K$-parameter has a rational center $P$ on the projective line by
properness. Write $j_r=J/K_r$ in lowest terms. Factor $J-j_*K_r$ over $\Q$, where $K_r$ is the reduced
denominator, and include the point at infinity by homogenization.
At each rational center over $j_*$ use $w=t-P$ or $w=1/t$ and write
\[
 j_r-j_*=c w^r(1+O(w)),\qquad d_r=d_0 w^v(1+O(w)).
\]
Here $r$ in the local calculation denotes the ramification index.
The second expansion is needed only for a prescribed twist.
Let $e=3,2$ respectively. Then $r\mid e$. Every unit congruent to
one has an $r$th root congruent to one. Absorbing the unit into $w$
by an invertible power series therefore gives a branch with
$w=\alpha z^{e/r}(1+O(z))$ precisely when
\[
 \alpha^r=\kappa/b^2,\quad\kappa=256/c
 \qquad\text{or}\qquad
 \alpha^r=\kappa/a^3,\quad\kappa=-11664/c
\]
respectively, with $\alpha\in\Q^\times$. For a prescribed twist
we must also have $D/d_r$ a square in $K$. This means even valuation
and square leading coefficient, again by Hensel's lemma.

For $j_*=0$, a triple branch requires $B_3=[1/\kappa]_3$.
A simple branch imposes no cube condition. In both cases
$[\alpha]_2=[\kappa]_2$. Every prescribed twist here has $v=1$,
so its condition is $B_2=[d_0\kappa]_2$.
For $j_*=1728$, a double branch requires $A_2=[\kappa]_2$.
The only prescribed twist has $r=2,v=1$. Either sign of $\alpha$
is allowed, so $a d_0\alpha$ must be a square for one of these
signs. Equivalently $\kappa d_0^2/a$ is a fourth power. This condition
already gives a rational $\alpha$. The simple branch at $1728$
has unrestricted twist.

For example the two rational centers for $(9,4,1)$ are $1,-1$,
both of multiplicity three with $c=124416,1119744$, respectively.
Thus $1/\kappa=486,4374$, giving cube classes $18,6$.
For $(4,1,1)$ the center is zero and
$(c,d_0)=(-1,-1728)$, giving $A_4=1$.
The full list of rational centers, orders, leading coefficients and
power classes used in this calculation is in
\texttt{arithmetic/maps/special.csv}, generated by
\texttt{special.py} from the printed functions.
\end{proof}

\paragraph{Changes of parameter and intersections.}
The character over a specified rational $H_r$-orbit is unique.
For the same $j$, another orbit may impose another twist.
In rows $(4,1,1),(12,1,1),(28,1,1)$ put $v=-t$, and in
$(8,1,1)$ put $v=-2/t$. Substitution gives
$j_r(v)=j_r(t)$ and $d_r(v)=-d_r(t)$ in $\Q(t)$ in all four
cases. Thus changing the overall sign of the prescription in any
one of these rows preserves the parametrized set by a rational
involution. This observation does not identify the two twists at
a fixed ordinary parameter.

In particular all curves at each of the two special invariants lie
in the union. The row tests
can overlap. For example, at $j=54000$ the row $(9,3,1)$ allows all
twists, and $(3,1,1)$ with $t=1$ allows the class of $-30/11$.
For any specified ordinary invariant, factoring the homogeneous
numerator of $j_r-j$ and testing the surviving square classes gives
\emph{all} applicable labels. Two containment tests may use different
bases. If simultaneous groups are desired, pull the groups to their
least common multiple and intersect one with every conjugate of the
other. Both bases lift to that modulus by surjectivity of reduction
on $\GL$, prime by prime. Conjugating the first basis to the standard one proves that the
union of these tests is exact.

%% file: corrections.tex
\subsection*{Version and indexing conventions}
The following comparisons use the deposited dissertation, version 1 of the joint preprint, and the published article. We normalize the modulus using the generating matrices. The generators match in all three versions with this convention. The results in Sections~\ref{census} and~\ref{arith} give checks of the resulting labels that do not require choosing between competing derivations by inspection.

\paragraph{The index set.}
In \cite[(1.11)]{V} keep one occurrence of $(5,2,1)$ and replace the other two by $(5,1,2)$ and $(5,2,2)$. Replace $(12,1,2)$ and $(14,4,2)$ by $(12,4,2)$ and $(14,1,2)$, respectively. The preprint has the same three indexing issues. Equation (10) of the journal version fixes the level-5 repetitions but retains the two incorrect triples at levels 12 and 14. Use the 50 rational labels of Appendix~\ref{generators} as the explicit index set for the containment statement in all versions. Two generator labels on p.~95 of \cite{V} and in the level-14 displays of the joint work begin with 12. Their indices are $(14,1,2)$ and $(14,3,2)$.

There are two further list slips. In the sentence after
\cite[(1.9)]{V} and after (8) in both joint versions the previously
defined example is $(6,1,1)$. Replace $(8,1,1)$ there. In the level-14
sublist $G_{\mathrm{MT},2}^{\max}(0,14)$ on p.~94 of \cite{V},
p.~36 of the preprint and p.~44 of \cite{JV}, replace one of the
two occurrences of $G_{14,2,1}$ by $G_{14,1,2}$.

\paragraph{Levels 6 and 10.}
For $(6,3,k)$ use the order in the final tables. The derivations on p.~71 of \cite{V} and p.~35 of \cite{JV} reverse the two square classes. For $(10,2,1)$ use $-10$ in place of the leading $-2$ in the final twist tables, retaining the factor 5 for $(10,2,2)$. This agrees with the derivation in \cite[p.~40]{JV}. These exchanges affect the correspondence with individual generators even when the union is unchanged. The preprint also exhibits these differences between text and tables.

\paragraph{Levels 12 and 14.}
The two unsquared substitutions occur in all three final tables of invariants. At level 14 the dissertation's first and third pairs need the factors in Appendix~\ref{formulas}. The first pair in the joint tables already has the required square classes, and the second pair is unchanged throughout. For the third pair take the character on the invariant line at 7 for $k=1$ and the quotient character for $k=2$ in the sense of the diagonal Legendre symbols. For example, the first matrix of $(14,3,1)$ acts by 3 on the line spanned by $(1,2)^t$ modulo 7 and by 4 on the quotient. Its permutation sign at 2 is $-1$. The symbol of 3 is $-1$, selecting the line. This fixes the convention in \cite[(81)]{JV}. The middle quartic in $H_3$ must contain $-2t$, where the joint tables in the level-14 entry print $-2$. Restoring that variable alone leaves the order of the two square classes to be corrected. The identities in Section~\ref{ident} check the level-28 signs as well.

\paragraph{Changing bases and examples.}
After (101) in \cite{JV}, the identifications of the sign-enlarged
groups for $(28,2)$ and $(28,3)$ with those for $(14,6)$ and
$(14,7)$ are up to conjugation. In the printed bases the reductions
modulo fourteen have order $252$ with intersection of order $12$
in each comparison. Conjugating the level-28 projection by
$\operatorname{diag}(1,5)$ modulo fourteen gives equality. This can
be checked on the two generator lists. In (81), the maps from the
level-seven group in the last three parts should carry the subscript seven.

For the introductory curve $y^2+xy+y=x^3-x^2-56x+163$ the level-three
parameter is $2$, since $J_3(2)=107811/8$, whereas $J_3(1)=54000$.
Completing the square and removing the quadratic term gives the
short form with coefficients $uD^2 v^4,4uD^3 v^6$ for
$D=-198/59$, $v=59/132$ and $u=u(107811/8)$.

%% file: field8.tex
\subsection*{Two division fields at level eight}
The degree-six hypotheses on the two-division field in
\cite[(71)--(72)]{JV}, in (84)--(85) of the preprint and in
\cite[(5.13)--(5.14)]{V} are too strong. Here is a replacement
that also works for small images. For $E/\Q$ put
$K=\Q(E[2])$, $X=\Q(x(P):P\in E[4]\setminus\{O\})$ and
$F=\Q(E[4])$. Let $G=G_{(8,1,1)}$ and $H=\langle G,-\id\rangle$
modulo eight.

\begin{proposition}\label{field-eight}
The image modulo eight lies in a conjugate of $H$ if and only if
\[
 \Q(\sqrt{\Delta_E})=\Q(i)\quad\text{and}\quad X=K.
\]
It lies in a conjugate of $G$ if and only if these two conditions hold
and $\Q(\zeta_8)\subseteq F$.
\end{proposition}
\begin{proof}
Let $L$ be the image modulo four. By the discriminant character and
the Weil pairing the first condition says that
$L\le C=\{x\in\GL(R_4):\det x=\varepsilon_2(x)\}$, identifying
$-1$ with $3$. A matrix fixing every $x$-coordinate sends each vector
to itself or its negative. Applying this to a basis and its sum shows
it is $\pm\id$. Since $K\subseteq X$, equality says precisely that
the kernel on $L$ of reduction modulo two is contained in
$\{\pm\id\}$. The third condition says that the determinant modulo
eight factors through a surjective lift $f:L\to R_8^\times$ of
the determinant modulo four.

Close the generators in Appendix~\ref{generators} together with
their negatives to find $|H|=192$. This is the full inverse image
of $T=H(4)$ of order twelve. Direct multiplication gives $T\le C$
with reduction kernel $\{\pm\id\}$. Also $|G|=96$, $G(4)=T$,
and each $x\in T$ has just one determinant $\delta(x)$ among its
lifts to $G$. The eight lifts to $G$ exhaust the lifts with that
determinant. This proves necessity.

For sufficiency the following finite test is small enough to repeat
directly. In $C$ of order $48$, start at the identity subgroup.
For each new subgroup adjoin each outside element in turn and close
under multiplication. Keep each resulting subgroup once and discard
those violating the kernel condition. That violation persists in
overgroups. This gives $40$ subgroups, including the starting one.
Keeping full determinant modulo four gives the first row below.
For each such $L$ assign each generator one of the two possible
determinants lifting its own, propagate by multiplication, reject
inconsistent assignments and keep surjective maps. Their totals,
counted with $L$, are in the second row.
\[
\begin{array}{c|rrrr}
 |L|&2&4&6&12\\\hline
 L&12&6&8&4\\
 (L,f)&0&12&0&8
\end{array}
\]
For each $L$ one of the $96$ invertible matrices $z$ modulo four
has $zLz^{-1}\le T$. For each pair one can additionally require
$f(x)=\delta(zxz^{-1})$ for all $x\in L$. These are exact
element tests in \texttt{arithmetic/maps/field8.py}. Lifting $z$
to modulus eight proves both assertions.
\end{proof}

In fact $X=K$ alone implies the discriminant condition.
The subgroup fixing $K$ then acts by scalars $\pm\id$ on $E[4]$,
hence fixes $i$ by the Weil pairing. A subgroup of $S_3$ with a
quadratic quotient is $C_2$ or $S_3$ and has just one such quotient,
the sign. It follows that $\Q(\sqrt{\Delta_E})=\Q(i)$.
In particular $\sqrt{2}\notin K$. Under $X=K$, the extension
$F/K$ has degree at most two. Thus $\Q(\zeta_8)\subseteq F$
is equivalent to $F=K(\sqrt{2})$, or equivalently to the twist by
$2$ having all its four-torsion defined over $K$.

\begin{example}\label{eight-counter}
Take $E_0:y^2=x(x^2-6x+25)$. The points
$P=(5,10)$ and $Q=(5+10i,-10+30i)$ double respectively to $(0,0)$
and $(3+4i,0)$, which are independent, so $P,Q$ are a basis of
$E_0[4]$. Moreover $Q+\overline Q=P$. Thus the action factors
through $\Q(i)$, with conjugation given by
$\left(\begin{smallmatrix}1&1\\0&-1\end{smallmatrix}\right)$.
Twist by $2$ to get $E:y^2=x(x^2-12x+100)$. On four-torsion
this multiplies the action by the character of $\Q(\sqrt2)$.
It follows that $K=X=\Q(i)$, $F=\Q(i,\sqrt2)$ and
$\Q(\sqrt{\Delta_E})=\Q(i)$. Hence both containments hold,
even though $[K:\Q]=2$. Alternatively, $j=237276/625$ at
$t=-5$ in $(8,1,1)$, with twist $13/17$. Translating $x$ gives
the short coefficients $52,272$, with $D=17/13$ in the same
square class. The rational point of order two gives an overlap
with $(2,1,1)$ at $t=-64/25$.
\end{example}

%% file: versions.tex
\paragraph{The cubic auxiliary functions.}
The coordinates at indices $5,6,7$ of level $14$ also change between
versions. Write $x_i(t)$ for the dissertation and preprint coordinates
in Appendix~\ref{formulas}. Table~1 of the journal version gives
\[
 y_5(v)=\frac{v^3+8v^2+5v-1}{7(v^3+v^2-2v-1)},\quad
 y_6(v)=-\frac{v^2-v}{v^3-2v^2-v+1},\quad
 y_7(v)=\frac{v^3+2v^2-v-1}{7(v^2+v)} .
\]
Direct cancellation gives $y_i(v_i)=x_i(t)$ for
\[
 v_5=-\frac{5t+35}{t+182},\qquad
 v_6=\frac{5t+33}{t+25},\qquad
 v_7=\frac{4t}{t-2}.
\]
All three changes are projective automorphisms over $\Q$.
They identify the compositions for both $j$ and the prescribed
twists, including the related level-28 entries. At $v=\infty$ the
first yields $j=21609$, also obtained at $0,-1$, with unrestricted
twist. The other two give poles. Since the full projective fibers of
the three maps over $4374$ are devoid of rational points, none can
supply that value in the journal coordinates either.

\paragraph{Checking the level-nine sources.}
With the left action on columns used in \cite[\S1.3, Prop.~2.6]{SZ},
the first four level-nine groups agree, on adjoining the sign, with
rows 14, 16, 20 and 10 of its Table~1. Use the paths
$14\to4\to2\to0$, $16\to6\to2\to0$, $20\to7\to2\to0$
and $10\to0$ to recover the functions of Appendix~\ref{formulas}.
For the alternative path from row 14 use the preprint's
$14\to9\to3\to1\to0$. The published supplement instead gives
$14\to10$ for this second edge and $9\to1$. These would imply
degrees $2\cdot27$ and $3\cdot3$, inconsistent with $36$ and $18$.
In the level-nine derivation of \cite{JV} the group on the right
of the identification of $G_{9,i,1}$ should have index $i$
throughout.
For row 10 compare \cite[pp.~2, 5, 7]{Elkies}. Two transcription
issues in that version matter for a direct check. Its displayed lifts
$[0,2,4,0]$ and $[4,1,-3,4]$ generate a group of order $648$ modulo
nine. The cube of their product is $[2,6,3,5]$. Taking $[0,4,2,0]$
for the first lift instead gives order $24$, with first square
$-\id$, second cube $\id$ and product cube $\id$, as for the printed
reductions modulo three. Negating the first generator gives product
cube $-\id$ and the same subgroup. After adjoining $2\id$ and
$\operatorname{diag}(-1,1)$, conjugation by $[0,1,4,6]$ gives the
printed group $(9,4,1)$. These assertions can be checked by closing
under multiplication.

The two displays of the function on p.~5 of \cite{Elkies} have values
$-4374$ and $-918$ at infinity when read literally. Both signs before
the fractions should be positive to agree with \cite[Table~1]{SZ}
and the value in \cite[p.~7]{Elkies}. Indeed, with the sextics
$A_*, B_*$ in the second display for $f$ there, direct multiplication gives
\[
 j_{9,4}(t)-1728
 =\frac{27 A_*(t)^2 B_*(t)^2(2t^3-3t^2+4)}{(t^3-3t-1)^9}.
\]
The independent certificate of Section~\ref{ident} identifies this
map without relying on a choice between the printed signs.

%% file: infinity.tex
\subsection*{The missing point of the displayed affine list}
Even after correcting the displayed functions, the affine list omits every rational twist at one invariant. The following check also gives a way to use the tables with only affine parameters and a single additional $j$-value.

\begin{corollary}\label{infinity}
With the maps in Appendix~\ref{formulas}, all twists of $j=4374$ occur in $(9,4,1)$ at $t=\infty$, and no finite rational parameter in any row gives that invariant. This is the only $j$-value that must be added to the corrected affine list. For all other admissible points at infinity there is a finite substitute in the same row giving the same twist class.
\end{corollary}
\begin{proof}
As in the example at $1/0$ in \cite[\S4, p.~7]{Elkies}, the ratio of leading coefficients in $j_{9,4}$ is $2\cdot3^7$. In particular
\[
 y^2=x^3-\frac{8748}{49}x-\frac{34992}{49}
\]
has this invariant and satisfies the containment of Theorem~\ref{ariththm}. For the other eight pairs with admissible infinity, substitute the following values for all their indices $k$.
\begin{center}
\small
\begin{tabular}{@{}lrrrrrrrr@{}}
\toprule
$(m,i)$ & $(7,3)$ & $(9,3)$ & $(14,3)$ & $(14,5)$ & $(14,6)$ & $(14,7)$ & $(28,2)$ & $(28,3)$\\
\midrule
$t$ & $0$ & $1$ & $0$ & $-46/3$ & $-157/21$ & $2/21$ & $-157/21$ & $2/21$\\
\bottomrule
\end{tabular}
\end{center}
In each column direct substitution gives the same $j$ as at infinity. For prescribed twists the quotient by the leading-coefficient ratio is a rational square. These checks are included in \texttt{src/infinity\_proof.py}.

It remains to rule out all affine preimages of 4374. For each distinct map $J/K$, take the primitive integral polynomial proportional to $J-4374K$. Except at $(9,4)$ the following primes preserve degree and give no root upon evaluation at each residue. We list a single pair for each equal map.
\begin{center}
\small
\begin{tabular}{@{}rl@{}}
\toprule
Prime & $(m,i)$\\
\midrule
2 & $(14,1),(14,2),(14,3),(14,4),(14,5),(28,1)$\\
3 & $(10,1),(10,2)$\\
5 & $(2,1),(3,1),(6,1),(6,2),(9,1),(9,2),(9,3),(12,1),(12,2),(12,3),(12,4)$\\
11 & $(8,1),(10,3),(14,6),(14,7)$\\
13 & $(4,1)$\\
\bottomrule
\end{tabular}
\end{center}
At $(9,4)$ the degree drops from 27 to 26. Up to a constant, the polynomial factors into the following three polynomials in descending coefficient notation.
\[
\begin{aligned}
 &[7,12,-12,-38,-12,30,22],\\
 &[3,0,-14,6,33,-14,-36,12,19],\\
 &[1,6,12,20,63,126,114,72,63,-22,-60,42,49].
\end{aligned}
\]
The same tests apply to these factors modulo 13, 2 and 5 respectively. A rational root would have denominator prime to the indicated prime by the leading coefficient condition and would reduce to a root. This proves the assertion.
\end{proof}

The unsquared level-12 substitutions in the original tables cannot supply $4374$ either, since their rational values already belong to the $(12,1)$ map. This issue is independent of the change in degree at level 12.

Even using the erroneous constant term in the level-six derivation
adds no preimage. The resulting equation for $4374$ has numerator
proportional to $703t^8-24868t^6+189810t^4-683316t^2+512487$,
which has no rational root. The omission is coordinate-dependent.
One may replace $t$ by $1+1/w$ in the single row $(9,4,1)$ and
cancel before evaluation. Then $w=0$ gives $4374$ and the point
removed from the parameter line has $t=1$, where $j=0$ is already
excluded from Theorem~\ref{ariththm}.

%% file: omissions.tex
\subsection{Further errors in the affine union}\label{old-union}
There are two different questions about omissions.
Corollary~\ref{infinity} compares the \emph{corrected} functions
on the affine and projective lines. For the original statements
\cite[Thm.~1.1.6]{V} and \cite[Thm.~1.5]{JV}, the sets of twists
already differ over finite parameters.

\begin{proposition}\label{infinite}
There are infinitely many distinct ordinary rational invariants for
which the earlier tables miss both correct $(14,3)$ twists, even if
one allows all intended indices. At the same invariants the two
joint versions also introduce spurious twists. This holds at
$j=j_{7,3}(t)$ for all but finitely many integers
\[
               t\equiv -2\pmod{93\,860\,910}.
\]
\end{proposition}
\begin{proof}
Write $A=rs$ in the notation of Appendix~\ref{formulas} and
$D=d_{7,3}$. For the middle quartic of $H_3$ put
\[
 b(x)=3x^4-4x^3-5x^2-3,\qquad c(x)=3x^4-4x^3-5x^2-2x-1.
\]
The first is the printed joint level-14 quartic, the second the
correct one. In each of the following pairs the second entry
multiplies the first by $-7$. The level-seven pair starts at $D$,
the corrected level-fourteen pair at $AD$, and the dissertation's
level-fourteen pair repeats the level-seven one. At the same
parameter $x$, the ratio of the first joint table entry to the
first corrected one is
\[
              -7\,\frac{b(x)}{c(x)}
                   \left(\frac{2}{7A(x)}\right)^2 .
\]
We discard the finitely many parameters where a numerator or
denominator used in the argument vanishes or $j$ is special.

The following are all rational parameters for this invariant, in
the common level-seven and level-fourteen map, with $\ell$ as shown.
Direct substitution leaves $j$ fixed and gives
$D(x)=D(t)/\ell^4$ and $A(x)=A(t)/\ell^6$.
The last two columns evaluate the indicated integral polynomials
at $t=-2$.
\[
\begin{array}{c|c|r|r}
 x &\ell &\ell^4 b(x)&\ell^4 c(x)\\ \hline
 t&1&57&63\\
 1/(1-t)&t-1&-297&-189\\
 (t-1)/t&t&-201&-217
\end{array}
\]

To see exhaustiveness, for each distinct map $F=J/K$ form
$J(X)-j_{7,3}(t)K(X)$. For $F=j_{7,3}$ first divide out the three
linear factors with the displayed roots. Clear denominators and
remove common polynomial factors of the coefficients, then take
primitive integral content in the two variables. At $t=-2$ the
leading coefficient in $X$ is nonzero modulo the indicated prime,
and evaluation at every residue gives no zero.
\begin{center}\small
\begin{tabular}{@{}rl@{}}
\toprule
Prime & Map indices, with one representative per function\\\midrule
2 & $(3,1),(5,1),(5,2),(7,1),(7,2),(7,3),(9,4),(10,3),(12,1),(12,4)$\\
5 & $(4,1),(8,1),(12,2),(12,3),(14,6),(14,7),(28,1)$\\
11 & $(2,1),(6,1),(6,2),(9,1),(9,2),(9,3),(14,5)$\\
17 & $(14,4)$\\
\bottomrule
\end{tabular}
\end{center}
These finite tests, reproduced in \texttt{arithmetic/maps/progression.py},
persist on the progression. The leading coefficient excludes a
root at infinity as well. Thus there is no other rational parameter
by the rational root test. The old unsquared substitutions range in
the $(12,1)$ map. The journal changes of coordinate are projective
automorphisms, so introduce no new solutions.

Finally the modulus is $2\cdot3^3\cdot5\cdot11^2\cdot13^2\cdot17$.
Since $A(-2)=91$, the ratio between the correct level-fourteen
and level-seven prescriptions has odd valuation at $13$, even
allowing either multiplier $-7$. Both quartics in each line are
units there after clearing the displayed denominators, so the
joint level-fourteen entries also differ from the level-seven ones.
The ratios $b(x)/c(x)$ have odd valuation at $3,11,3$ respectively,
as is seen from the last two columns. The prime powers in the modulus
preserve these valuations. Thus none of the joint level-fourteen
entries matches either correct level-fourteen class at any of the
three parameters. The map $j_{7,3}$ is nonconstant, proving
infinitude of the distinct invariants.
\end{proof}

For example, at $t=-2$ the invariant is $-56723625/13$.
The level-seven classes have squarefree representatives $310,-2170$.
The missing classes are $28210,-4030$. The literal first joint
level-fourteen prescription at $-2$ gives $-1607970$.
A separate error occurs at $(14,1)$ in Table~VI of \cite{V}.
The pair there copies $d_{7,2}$ and $-7d_{7,2}$.
At $j=-2146689/1664$ this loses $-324779,46397$ and adds
$285287102,-1997009714$ if both printed formulas are used.
For $-1607970$ in the first example and $285287102$ in the
second, the prime certificates in \texttt{examples/witnesses.txt}
also give all traces modulo $8,9,10,12,28$ by direct point counts.

\paragraph{Index restrictions.}
If we retain only defined rows of each printed index set, further
classes disappear. In the following table V denotes the dissertation,
P the preprint and J the journal version. The missing classes reappear
upon admitting the specified omitted index in those versions.
\begin{center}\small
\begin{tabular}{@{}lrrl@{}}
\toprule
Index& $j$ & Class & Versions\\\midrule
$(5,1,2)$ & $-4096/11$ & $-95$ & V, P\\
$(5,2,2)$ & $-102400/3$ & $41$ & V, P\\
$(12,4,2)$ & $406749952$ & $-1076467$ & V, P, J\\
$(14,1,2)$ & $-2146689/1664$ & $46397$ & P, J\\
\bottomrule
\end{tabular}
\end{center}
The four displayed witnesses use $t=1,3,1,-1$, respectively.
For each comparison, factor the reduced numerator of $j_r-j$ over
$\Q$ for every map, retain the rational roots, and evaluate all
defined twist entries there modulo squares. The full lists in
\texttt{arithmetic/maps/unions.json} distinguish the printed tables
from their restrictions to defined indices. The calculation uses
the uniform equation specified in each theorem.

More generally this same test decides the difference at any given
ordinary rational invariant. In the full tables a missing class
can only come from $4374$, the third level-fourteen pair, or for
the dissertation also the first such pair. Indeed the old
level-twelve substitutions give a superset with free twist, the
other label exchanges preserve unions, and the changes of
coordinates and alternatives at infinity were checked above.
For the indexed versions one must also test the absent rows.
Other coincidences are accounted for by subtracting the classes
supplied by \emph{all} remaining rational preimages.

%% file: higher.tex
\section{A finite search in each genus}\label{h:fixed}
The question at the end of \cite[pp.~134--135]{V} and
\cite[\S7]{JV} asks which maximal missing trace groups of genus
one give infinitely many rational points on the coarse modular
curve. The preceding argument in those works also raises a
question about prime divisors of the level. To separate the two
issues, we first distinguish abstract groups from groups containing
the image of an elliptic curve.

\paragraph{Dissertation, p.~7.}
In the deposited PDF of \cite{V} the tags (1.5) and (1.6) appear
without their displays. Restore them as follows, in agreement with
\cite[(5) and preceding notation]{JV}. Write $A=\GL(\Zh)$.
\begin{equation*}
\begin{aligned}
 G_1\doteq G_2&\iff G_1=zG_2z^{-1}\text{ for some }z\in A,\\
 G_1\mathrel{\dot\subseteq}G_2&\iff G_1\subseteq zG_2z^{-1}\text{ for some }z\in A,\\
 G_r&=\{x\in G:\tr x\equiv r\bmod m_G\}.
\end{aligned}\tag{1.5}
\end{equation*}
\begin{equation*}
\begin{aligned}
 \mathcal G&=\{G\le A:G\text{ open},\ \det G=\Zh^\times\},\\
 \mathcal G(g)&=\{G\in\mathcal G:X_{\langle G,-\id\rangle}\text{ has genus }g\},\\
 \mathcal G_{\rm MT}&=\{G\in\mathcal G:G_r=\varnothing\text{ for some }r\in\Z\},\\
 \mathcal G_{\rm MT}^{\max}&=\{\text{maximal members of }\mathcal G_{\rm MT}
      \text{ under }\mathrel{\dot\subseteq}\},\\
 \mathcal G_{\rm MT}(g)&=\mathcal G_{\rm MT}\cap\mathcal G(g),\qquad
 \mathcal G_{\rm MT}^{\max}(g)=\mathcal G_{\rm MT}^{\max}\cap\mathcal G(g).
\end{aligned}\tag{1.6}
\end{equation*}
Here $m_G=M$ in the notation of this paper. Maximality is imposed
before restricting the genus.

\subsection{Prime divisors of the level}
The open image theorem and the uniformity question in this discussion
require the non-CM hypothesis. If a maximal missing trace group $G$
contains the image of a non-CM curve in some basis, its
determinant-one level $s$ divides the corresponding level $s_E$
of the image by inclusion. Since $M\mid s^2$, any restriction on
the primes dividing $s_E$ passes to $M$ in this situation. The assertions in
\cite[(7.1)]{V} and \cite[(106)]{JV} cannot extend to all the groups
in (1.6) and \cite[(5)]{JV}. The following example shows why,
independently of uniformity.

\begin{proposition}\label{h:prime}
For every prime $p$ the inverse image of the stabilizer of a nonzero
vector modulo $p$ is a full-determinant maximal missing trace group of
exact level $p$.
\end{proposition}
\begin{proof}
Take the first basis vector. The stabilizer consists of matrices
$\left(\begin{smallmatrix}1&b\\0&d\end{smallmatrix}\right)$ with $d\ne0$,
so omits precisely $1$. For any exterior matrix
$z=\left(\begin{smallmatrix}a&b\\c&d\end{smallmatrix}\right)$,
left multiplication by a stabilizer element with upper right entry
$x$ and lower right entry $y$ gives trace $a+cx+dy$. If $c\ne0$,
take $y=1$ and solve for $x$ to obtain $1$. If $c=0$ then $a\ne1$
and $d\ne0$, so take $y=(1-a)/d$. The stabilizer is proper, and
every adelic overgroup contains the principal kernel at $p$, so
this proves maximality and exact level even at $p=2$.
\end{proof}

\begin{proposition}\label{h:effective}
For each $g\ge0$ the list of full-determinant maximal missing trace
groups of genus $g$ up to conjugacy is finite and effectively
computable. One may take
\[
 M\le 4\left\lfloor 800(g+1)/7\right\rfloor^2 .
\]
\end{proposition}
\begin{proof}
In the notation of Section~\ref{census} let $n$ be the level of $T$ and
$\mu$ its index. Stothers \cite{hSt} gives $n\le\mu$. The complex
gonality is at most $g+1$ by Riemann--Roch and at least $7\mu/800$ by
\cite[Thm.~0.1]{Abr}. Now $s\mid 2n$ by Section~\ref{census} and
$M\mid s^2$ by Theorem~\ref{main}. At each possible modulus one can
enumerate subgroups of a finite group, check levels and genus and
adjoin representatives of all exterior cosets to test maximality.
\end{proof}
This gives a finite range for the search proposed in
\cite[\S3.1]{JV} without assuming uniformity. An effective list of
groups alone does not compute the rational points of their curves.

\section{The searches in genera one and two}\label{h:one}
Write $P=\langle G,-\id\rangle$, let $N$ be its general-linear level,
and put $X=X_P$ and $i=[\GL(\Zh):P]$. Thus $N$ may differ from $M$.
We count conjugacy classes of $P$, retaining the map to the $j$-line.
Throughout these sections the hypotheses on $G$ are full determinant
and maximality among all open groups missing a trace.

\begin{theorem}[Computational census]\label{h:census}
There are $95$ conjugacy classes of $G$ of genus one and $51$ of genus
two. They give $63$ and $21$ classes of $P$, respectively. In genus one
$61$ Jacobians have rank zero. The other two have rank one and both
curves have empty real locus.
\end{theorem}

\noindent The proof occupies this section. Both enumerations start from
the same tables of Cummins and Pauli~\cite{CP,hTables}. In positive
genus we rely on the completeness of those tables. The reconstruction
in Section~\ref{census} applies only to genus zero.
\begin{center}
\small
\begin{tabular}{@{}lrr@{}}
\toprule
Step & $g=1$ & $g=2$\\\midrule
Projective classes under $\mathrm{PSL}_2(\Z)$ &187&177\\
Rows up to $\mathrm{PGL}_2(\Z)$ &163&145\\
After conjugacy in the full linear group &161&142\\
Determinant-one parts $S$ after lifting signs &436&371\\
Classes tested using $M\mid s^2$ &10,693&5,400\\
Classes tested using the normalizer bound &13,621&6,582\\
First omissions &193&80\\
Maximal groups $G$ &95&51\\
After adjoining $-\id$ &63&21\\
Passing the integral complex conjugation test &52&20\\
Rational cusps, summed over $P$ &71&33\\
Rational CM points, summed over $P$ &22&10\\
\bottomrule
\end{tabular}
\end{center}

\paragraph{Finite groups.}
Apply the search of Section~\ref{census}, changing the cycle test to
$c(a)+c(ab)+c(b)=\mu+2-2g$. In particular we lift signs at $2n$,
take compatible maps of the unit group into the normalizer quotient
of $S(s)$, and remove groups already missing a trace at a proper
divisor. If the group generated by adjoining one exterior coset
representative still misses a trace, discard the candidate.
A missing trace at the level of any strict overgroup would persist at
$M$ and hence in such a generated subgroup. This includes overgroups
of smaller genus. No admissibility test was imposed. In particular
the genus-one class with $(s,M)=(6,36)$ is retained, as required
by Example~\ref{ex-admissibility}. A separate containment test among
the $73+193+80$ first omissions explains why global maximality
matters. Seven genus-one and $23$ genus-two candidates have
strict overgroups on these lists only in smaller genus.

The second implementation uses the unit bound of
Section~\ref{reruns}. For the $2{,}928$ and $1{,}182$ additional classes
outside the square bound, the trace set is the full inverse image of
its reduction at $\gcd(M,s^2)$ in every case. The two runs give a
bijection on maximal classes by explicit conjugation of the full
matrix sets. The files \texttt{match-1.csv} and \texttt{match-2.csv}
record the changes of basis and omitted residues. A third, blind
enumeration from the same projective tables gave conjugate groups
in every case, with identical omitted residues. To identify the
classes after adjoining the sign, reduce to minimal level and compare
actions on $\GL(R_N)/P(N)$ of $J_0,U_0$ and every $\mathrm{diag}(d,1)$
for $d\in R_N^\times$. These generate the group. Numbering cosets in
breadth first order from each possible origin and minimizing the
resulting permutation lists tests isomorphism of transitive sets,
equivalently conjugacy of stabilizers.

\paragraph{Real and special fibers.}
We call a point ordinary here when $j\ne0,1728,\infty$.
On integral homology complete a primitive vector fixed by complex
conjugation to a basis. Since the determinant is $-1$, the matrix is
$C_b=\left(\begin{smallmatrix}1&b\\0&-1\end{smallmatrix}\right)$.
Adding a multiple of the first vector to the second changes $b$ by
an even integer. Via complex uniformization it is therefore necessary
that $C_0$ or $C_1$ fix a coset for an ordinary real point.
A smooth real point would give an arc of real points, hence an ordinary
one. Testing only trace zero and determinant $-1$ at $M$ leaves an
extra genus-one class, \texttt{g1-N12-i32-1}. In the basis of
\texttt{match-1.csv} the candidate matrices $A$ reduce modulo four
to $(1,2,2,3)$ or $(3,2,2,1)$ in row order. Both are the identity
modulo two, excluding $C_1$. In each case $(A-\id)/2$ is invertible
modulo two, excluding $C_0$.

The $U_0$-orbits are the cusps. The action of a cyclotomic unit $d$
on these orbits is induced by $\mathrm{diag}(d,1)$, as seen on the
Tate basis of a root of unity and a root of the parameter.
For rationality test all units. For a good finite field test the
Frobenius unit alone.

For CM use the thirteen class-number-one discriminants \cite[\S1]{hBaran}
\[
 -3,-4,-7,-8,-11,-12,-16,-19,-27,-28,-43,-67,-163.
\]
For an order $\mathcal O$ of discriminant $D$ choose the basis
$1,w$ with $w^2-tw+(t^2-D)/4=0$, $t=0$ or $1$ according to parity.
The lattice is free of rank one over the order by class number one.
On the cosets take orbits under $\mathcal O^\times$. By the reduced
CM image theorem \cite[Thm.~1.4]{hBC}, over the CM field the action
on these orbits is that of $(\mathcal O/N\mathcal O)^\times$, also at
primes of the conductor. Complex conjugation acts by $w\mapsto t-w$
up to a unit. Count orbits fixed by both actions. This accounts for
extra automorphisms without assuming surjectivity before dividing by
units. See \texttt{fibers-1.csv} and \texttt{fibers-2.csv}.

\newpage
\paragraph{Jacobian identification.}
When $g=1$, $\operatorname{Jac}(X)$ is an elliptic curve over $\Q$
even if $X(\Q)$ is empty. By \cite[Thm.~A.7]{hR} it is an isogeny
factor of $J_1(N^2)$. The associated weight-two newform orbit
has degree one by dimension. Its character is trivial since at
good primes the determinant is $p$ by the Weil pairing. The new
level divides $N^2$ by the oldform decomposition and equals the
conductor. We also use modularity over $\Q$ for the comparison
curves \cite[Thm.~A]{hBCDT}. PARI/GP
computes these newforms directly by \texttt{mfinit} on the new
subspaces and \texttt{mfsplit} in degree one. The union of divisor
lists has $71$ levels and gives $178$ forms. Computing conductors and
traces for $528$ models of \cite{hCr} supplies representatives for
all these forms. No completeness assumption on the curve file is
needed for this step.

Here are details of a short point count, cf.~\cite[\S5]{hR}.
For $p=5,7,11,13,17$ with $p\nmid N$ put $c_p$ equal to the number
of rational cusps over $\F_p$. For $E:y^2=x^3+Ax+B$ nonsingular over
$\F_p$ let $\pi_E$ act on $E[N]$. Then
\[
 \#X(\F_p)=c_p+\frac1{p-1}\sum_{A,B}^{\rm nonsing.}
       \#\operatorname{Fix}_{\GL(R_N)/P(N)}(\pi_E).
\]
Indeed each $\F_p$-isomorphism class gets weight $1/\#\operatorname{Aut}_{\F_p}E$
by scaling. Above a fixed geometric invariant, rational points are
Frobenius-stable orbits of geometric automorphisms. Averaging fixed
points of Frobenius composed with each automorphism counts those
orbits. Grouping the average by twisted conjugacy gives precisely the
weights above, including at $0,1728$.

Let $a=p+1-\#E(\F_p)$ and let $f$ be the largest prime-to-$p$ integer
on whose torsion Frobenius is scalar. If $r$ represents that scalar,
$(\pi_E-r)/f$ is integral on the prime-to-$p$ Tate modules and has
integral characteristic polynomial of discriminant $(a^2-4p)/f^2$.
This is a negative discriminant, so $3f^2\le4p$ and $f\le4$.
Units at $2,3,4$ are signs. Count full rational torsion of these
orders on the equation and a nonsquare twist to find $f$ and
$r=\pm1$, taking $r=0$ for $f=1$. At every prime dividing $N$ the
normalized matrix is nonscalar modulo that prime by maximality
of $f$ and the Chinese remainder theorem. It therefore has a cyclic
vector, which lifts to a cyclic basis. Using a companion matrix
and combining bases gives a representative for Frobenius
\[
 \begin{pmatrix}r&f\\-(p-ra+r^2)/f&a-r\end{pmatrix}.
\]
All $281$ comparisons agree with a separate count by quadratic forms.
At these primes of good reduction $p+1-\#X(\F_p)$ is the trace
on the Jacobian, whether or not $X$ has a rational base point
\cite[\S\S5.1, 6.1]{hR}. The $178$ pairs consisting of new level
and trace vector at primes $5$ through $47$ are distinct.
At each cover the level restriction and the good traces through
$17$ already leave just one candidate.
The resulting $21$ isogeny classes have matching upper and lower
rank bounds from \texttt{ellrank}. Only $900\mathrm{e}$ has positive
rank. It occurs twice, both times at $(N,i)=(30,72)$. In each case
the traces at determinant $-1$ are exactly
$\{5,6,10,20,24,25\}$ modulo $30$. This proves
Theorem~\ref{h:census}.\hfill$\square$

\newpage
\begin{corollary}\label{h:answer}
For a fixed $G$ as above, infinitely many distinct rational
$j$-invariants of elliptic curves with image contained in a conjugate
of $G$ occur if and only if $X$ has genus zero and a rational point.
Exactly $50$ conjugacy classes have this property. For each fixed
positive genus the union of such invariants is finite.
\end{corollary}
\begin{proof}
A genus-one curve with a rational point is isomorphic to its
Jacobian after choosing that point. Theorem~\ref{h:census} therefore
gives finiteness in genus one. Faltings \cite{hF} gives finiteness
in higher genus. Apply Proposition~\ref{h:effective} for the union.
A genus-zero curve with a rational point is a projective
line, and a nonconstant map has finite fibers. Off the three special
fibers, the frame argument in Section~\ref{arith} gives a curve over
$\Q$ for every rational point by twisting when necessary. The
genus-zero assertions follow from Theorems~\ref{groups} and~\ref{ariththm}.
\end{proof}
This answers the question for rational points of the coarse modular
curve and for distinct rational invariants, subject to the census.
No bound on the union over unbounded genera follows. A single invariant
can still contribute infinitely many isomorphism classes of twists.

\input{ranks}
\clearpage
\section{Which elliptic curves occur?}\label{h:tw}
For $g=1,2$ let $\mathcal E_g$ be the set of $\Q$-isomorphism classes
of elliptic curves whose image is contained, in some basis, in at
least one of the maximal groups of genus $g$. Define $\mathcal E_0$
likewise. These sets may overlap. We treat the analogue of the
union question in \cite[Thm.~1.1.6]{V}, including $0$ and $1728$. It does not require equality of
the image with a listed group.

\begin{theorem}[Computational containment test]\label{h:lists}
With \cite[Thm.~1 and Table~1]{hMR} and the other inputs
specified below, the following tables give the two sets. There are
$17$ distinct invariants in genus one, $13$ non-CM, and $8$ in genus
two, $2$ non-CM. For $j\ne0,1728$ use $E_{j,D}$ of
Section~\ref{arith}. The last column of the first table gives square classes.
No other invariant occurs.
\end{theorem}

\begin{center}
\small
\renewcommand{\arraystretch}{1.13}
\begin{tabular}{@{}cll@{}}
\toprule
$g$ & $j$ & Allowed $D$\\
\midrule
$1$ & $-121,\ -24729001$ & all\\
& $-25/2,\ -121945/32$ & all\\
& $-349938025/8,\ 46969655/32768$ & all\\
& $-13824$ & $\pm2,\ \pm6$\\
& $-35937/4,\ 109503/64$ & $\pm253,\ \pm506,\ \pm1518$\\
& $3375/2$ & $-35\cdot W$\\
& $-140625/8$ & $917\cdot W$\\
& $-1159088625/2097152$ & $-81492355\cdot W$\\
& $-189613868625/128$ & $-648574115\cdot W$\\
& $-32768$ & $-154,\ 14$\\
& $-12288000$ & $-2530,\ 7590$\\
\midrule
$2$ & $-121$ & $\pm473$\\
& $-24729001$ & $\pm651463$\\
& $-32768,\ -884736$ & all\\
& $54000$ & $\pm110,\ \pm330$\\
& $-12288000$ & $-7590,\ 2530$\\
\bottomrule
\end{tabular}
\par\smallskip
$W=\{1,-2,-3,6\}$ in $\Q^\times/\Q^{\times2}$.
\end{center}
Use the coefficient classes of Section~\ref{special-invariants} in
the following table. Each row is a union. We retain overlapping
conditions to show the contributions from different unit orbits.
\begin{center}
\small
\renewcommand{\arraystretch}{1.16}
\begin{tabular}{@{}cll@{}}
\toprule
$g$ & $j$ & Allowed coefficients\\\midrule
$1$ & $0$ & $B_3\in\{2,100\}$ or $B_2\in\{3,-1\}$ or
$B_6\in\{27,-16,-1,432\}$\\
& $1728$ & $A_2\in\{1,-1\}$ or $A_4\in\{1,-27,-3,108,12\}$\\
$2$ & $0$ & $B_2\in\{1,-3\}$ or $B_6\in\{80,-432,-2160,16\}$\\
& $1728$ & $A_4=1$\\
\bottomrule
\end{tabular}
\end{center}

\subsection{Rational points in genus one}
The CM calculation leaves exactly $0,1728,-32768,-12288000$.
To bound the other fibers, discard the covers failing the real test.
For each remaining curve put $k$ equal to the number of rational
cusps and CM points combined. Let $h$ be the gcd of the orders of
its Jacobian over $\F_p$ at good primes $5\le p\le47$ away from $N$.
The Jacobian has rank zero. Rational torsion injects under reduction
at these primes, including its $p$-part by torsion freeness of the
formal group over $p\Z_p$. Thus if $X(\Q)$ is nonempty, its size
divides $h$. The normalizer of $P(N)$ in $\GL(R_N)$ acts on frames
on the right. Modulo $P(N)$ it acts freely on ordinary fibers and
commutes with Galois. If this quotient has order $d$, then
\[
             \#X(\Q)=k+du
\]
for an integer $u\ge0$ bounding the number of non-CM rational
invariants on this cover. Include the empty set only if $k=0$.
This leaves $32$ covers on which a non-CM value is possible. The
sum of the individual bounds is $60$.

\input{lines}

\subsection{Rational points in genus two}\label{h:two}
The CM calculation gives $0,1728,54000,-12288000,-32768,-884736$.
We account for all $21$ classes of $P$ in turn. Below, a Borel is
the stabilizer of a line. The file \texttt{genus-two.csv} records the
reductions and relevant invariant lines.

\input{quotients}
\begin{enumerate}
\item The six classes at $(13,84)$ preserve a line modulo $13$.
For a non-CM curve the Borel cases of \cite[Thm.~1.8(i)]{hZ}
have index at most $42$ after adjoining the sign. Containment in
one of these six groups would require index at least $84$.
\item Three classes at $(14,48)$ and two at $(15,36)$ are direct
products. The first three have the order-three subgroup modulo $2$
and a triangular projection modulo $7$ with diagonal entries $a,b$
satisfying respectively $a^2=b^2$, $a^2=1$, or $b^2=1$.
The next two have a Sylow two-subgroup modulo $3$ and a triangular
projection modulo $5$ with $a^2=1$ or $b^2=1$. The product of the
orders equals the order of the group in each case. These are the
three pairs $[2\mathrm{Cn},7\mathrm{B}.6.k]$, $k=1,2,3$, and the
two pairs $[3\mathrm{Nn},5\mathrm{B}.4.k]$, $k=1,2$, of
\cite[Table~13]{hDG}, which have no noncuspidal rational points.
\item The covers of levels $22,44$ map to $X_0(11)$ and those
of levels $38,76$ to $X_0(19)$ by their invariant lines.
Both targets have genus one and rank zero. The trivial-character
weight-two spaces of cusp forms at $11$ and $19$ have dimension
one and their forms match $11\mathrm a$ and $19\mathrm a$,
respectively, with rank bounds $[0,0]$ as above. Apply
\cite[Thm.~1]{hMR} to the targets. For $X_0(19)$ the Borel
test eliminates all $52$ values. For $X_0(11)$ only
$-121,-24729001$ remain. At level $22$ both fail the group
test at $(p,a_p)=(13,-1)$. See \texttt{genus-two-sieve.csv}.

At level $44$ the group is exactly the intersection of the
Borel condition modulo $11$ with
$\sgn(x\bmod 2)=(-1)^{(\det x-1)/2}$. Both conditions hold
on the generators, and the intersection has index $24$.
Both values lift by the lines exhibited above, since $j-1728$
is $-43^2$ and $-4973^2$, respectively. The sign cuts out the
square class of $j-1728$ and the right side is the character
of $\Q(\sqrt{-1})$ by the Weil pairing.
\end{enumerate}

\noindent The two outstanding covers are excluded locally. We give
the details to avoid relying on parametrizations at these levels.

\input{local}

\subsection{Recovering quadratic twists}\label{h:translate}
We prove both inclusions for the entries of the first table.
For each actual rational point over $j\ne0,1728,\infty$,
a fixed coset at level $N$ lifts to a fixed coset modulo
$\langle G,-\id\rangle$ at $M$, since this group contains the
reduction kernel. The character of the quotient by $G$ therefore
supplies a twist for every group above this $P$, as in
Section~\ref{arith}. Every restricted pair in
\texttt{exact-twists.csv} has such a point by the preceding proofs. The groups containing $-\id$ impose
no twist restriction. For all other entries use the following finite
procedure, which avoids choosing a field of definition for a basis.

\paragraph{Necessary restrictions.}
For a group of level $M$ take $\Sigma$ to contain the primes of
$6M$, the denominators of the coefficients of $E_{j,1}$ and the
numerator of its discriminant $\Delta$. If the character of $D$
ramifies outside $\Sigma$, inertia there acts by $-\id$ on the
twisted $M$-torsion, which is impossible. Thus enumerate signed
squarefree $\Sigma$-units up to squares. For $5\le p<300$ outside
$\Sigma$ require a single matrix in $G(M)$ with
\[
 \det x=p,\qquad \tr x=\left(\frac Dp\right)a_p(E_{j,1})
       \quad\text{in } R_M .
\]
For even $M$ also require $\sgn(x\bmod2)=(\Delta/p)$.
This last test matters, for instance, at $54000$.
Call the surviving set $C_G(j)$. These tests alone provide only
upper bounds.

\paragraph{Sufficiency by changes of character.}
For a fixed cover take $L'$ to be the lcm of the levels in its
block, and work with the full inverse images there. In these blocks
the only enlargement needed is from odd $M$ to $2M$, with unrestricted
factor modulo two. Fix a source group $G_*$ in this block. For each
target $G'$ in the block verify on generators the inclusions
\[
 z^{-1}\bigl(\chi_d(\det x)\,\epsilon(x)^e\,x\bigr)z\in G'(L')
             \qquad (x\in G_*(L')) ,
\]
where $\chi_d$ is a quadratic Dirichlet character of conductor
dividing $L'$, $\epsilon$ is the sign modulo two, and $e=0$ or
$1$ with $e=0$ required at odd level. The middle expression is a
homomorphism. On an elliptic curve of invariant $j$ the twist
multiplier is the square class $d\Delta^e$. Let $B$ be the set of
multipliers from these verified inclusions. For every block and
invariant in \texttt{exact-twists.csv} the computation checks
\[
      D_* B=\bigcup_{G'} C_{G'}(j)
          \quad\text{for every }D_*\in C_{G_*}(j).
\]
Some $D_*$ occurs by the rational point argument. Therefore every
class on the right occurs. The matrices $z$ and characters appear in
\texttt{translations.csv}. As an example, at $j=3375/2$ a source
twist is either $-35$ or $105$ and the multipliers are $W$. Either
choice gives exactly $-210,-35,70,105$. This proves equality
for the union. It does not assert that every survivor for an individual
group occurs for that group. At $-35937/4$ and $109503/64$
take the union over two distinct covers.

\subsection{The extra automorphisms}
For clarity we give the separate computation behind the second table.
Put $n'=6$ or $4$ at $0$ or $1728$ respectively and use the curve
of coefficient one. Let $w$ be a primitive $n'$th root of unity
with $t=w+\bar w=1$ or $0$ respectively. Use
$T'=\left(\begin{smallmatrix}0&-1\\1&t\end{smallmatrix}\right)$
on the basis $1,w$ of $\Z[w]$, so on the curve $w$ acts by
$(x,y)\mapsto(w^{-2}x,w^{-3}y)$. Take the orbits of $T'$ on
$\GL(R_M)/G(M)$, this time before adjoining $-\id$.
An orbit of size $d$ is Galois stable exactly when its image is
a rational point on the corresponding special fiber. This follows
also by the unit test above. Passing from $G$ to
$\langle G,-\id\rangle$ induces a Galois-equivariant bijection
of unit orbits since $-\id$ is itself a unit.

For a stable orbit choose an origin $P_0$. The offsets
$\rho(\sigma)P_0=(T')^{e(\sigma)}P_0$ give a cocycle in $\mu_d$
via $e\mapsto w^{(n'/d)e}$ with the cyclotomic action.
Changing origin adds a coboundary.
Write $h$ for its Kummer class in $\Q^\times/\Q^{\times d}$.
Scaling the coordinates by $\alpha^2,\alpha^3$ with
$\alpha^{n'}=c$ identifies the coefficient-one curve with the
curve of coefficient $c$. Transported back to the first curve,
the new action is multiplied by the inverse of
$\sigma(\alpha)/\alpha$ in our unit convention. Thus a fixed
coset exists in this orbit exactly when $[c]_d=h$.

To compute $h$, unramifiedness outside $6M$ restricts its valuations
there to multiples of $d$. Enumerate representatives with exponents
$0,\ldots,d-1$ at the remaining primes, retaining both signs for
even $d$. At a split prime $p\nmid6M$ choose a primitive root
$r$ of $X^2-tX+1$ in $\F_p$ (the smaller positive residue
in the saved computations). Compute the base curve trace $a_p$
by counting and find $A,B$ satisfying
\[
 2A+tB=a_p,\qquad A^2+tAB+B^2=p,\qquad A+Br=0\bmod p.
\]
Frobenius acts as $A+BT'$. Indeed the two conjugate factors of the
characteristic equation commute with Frobenius and a nonzero
endomorphism is an isogeny. The vanishing differential selects the
factor at $r$. Compare the offset with the exponent of $r$ in
$h^{(p-1)/n'}$ modulo $d$. Complex conjugation supplies the sign
for even $d$. In that case an odd offset means a negative representative,
as follows by conjugating a $d$th root of a real number.
In the chosen lattice it can be taken to be $-\mathrm{bar}$
for $n'=6$ and $T'\mathrm{bar}$ for $n'=4$, where $\mathrm{bar}$
is conjugation in the order. Indeed its unit factor is well defined
up to a square. In the first case the real points $(0,\pm1)$ force
odd exponent since conjugation alone negates the line killed by
$w^2-1$ modulo three. In the second case a square factor would fix
all two-torsion, whereas only one nonzero point is real.
The real and split tests in \texttt{extra.csv} separate the entire
finite list of candidate classes in each case, so they identify the
existing class uniquely. This completes the proof of
Theorem~\ref{h:lists}.\hfill$\square$

\subsection{What the extension adds}\label{h:overlap}
For each nonspecial entry solve $J(t)-jK(t)=0$ over $\Q$ for every
corrected genus-zero function $J/K$ in Appendix~\ref{formulas}.
Check the point at infinity separately and apply its leading
coefficient rule. The files \texttt{genus-zero-roots.csv} and
\texttt{overlap.csv} give every parameter and the resulting sets.
Proposition~\ref{prop-special} already covers every curve of
invariant $0$ or $1728$ in genus zero.
\begin{itemize}
\item Relative to genus zero, genus one adds two new invariants,
$-13824$ and $-32768$. It adds all but finitely many twists at
the first six invariants of the first table, and exactly $22$
additional classes elsewhere. The latter comprise four at $-13824$,
two at $-32768$ and four at each of the four entries involving $W$.
\item Relative to genera zero and one combined, genus two adds all
twists at $-884736$ and all previously absent twists at $-32768$.
Both are CM. In particular the only new non-CM invariant through
genus two relative to the corrected genus-zero result is $-13824$.
\end{itemize}
For example $u(-13824)=-96$. The four new curves here have
$D y^2=x^3-96x-384$ with $D=\pm2,\pm6$. Their presence is a
congruence obstruction to certain traces. No converse from the
frequency of prime traces is used.

\input{direct}

%% file: ranks.tex
\subsection{The two curves with positive-rank Jacobian}
The table gives the multiplicities of the Cremona isogeny classes
among the $63$ covers. Class labels refer to Jacobians throughout.
\begin{center}
\small
\renewcommand{\arraystretch}{1.12}
\begin{tabular}{@{}lrlrlr@{}}
\toprule
Class & Count & Class & Count & Class & Count\\\midrule
$11\mathrm a$&5&$64\mathrm a$&1&$208\mathrm c$&1\\
$15\mathrm a$&11&$80\mathrm b$&1&$324\mathrm a$&1\\
$20\mathrm a$&4&$100\mathrm a$&3&$324\mathrm d$&1\\
$21\mathrm a$&1&$144\mathrm a$&7&$400\mathrm e$&3\\
$27\mathrm a$&1&$162\mathrm b$&1&$676\mathrm a$&2\\
$32\mathrm a$&1&$162\mathrm d$&1&$900\mathrm e$&2\\
$36\mathrm a$&7&$48\mathrm a$&8&$50\mathrm b$&1\\
\bottomrule
\end{tabular}
\end{center}
For the two covers of level $30$ the four trace computations are
identical. The last row counts the forms of level dividing $900$
remaining after each successive comparison, starting with $42$.
\begin{center}
\small
\begin{tabular}{@{}lrrrr@{}}
\toprule
$p$&7&11&13&17\\\midrule
Cusps over $\F_p$&2&0&2&2\\
Other points over $\F_p$&8&12&14&22\\
Jacobian trace&$-2$&0&$-2$&$-6$\\
Remaining forms&8&2&2&1\\
\bottomrule
\end{tabular}
\end{center}
The surviving class is represented by
$y^2=x^3-300x-1375$. Its rank cannot be used to infer a rational
base point on either cover. Indeed complex conjugation would have
trace zero above determinant $-1$, which is impossible on both.
This explains why a search stopping after computing the ranks would
give a misleading answer to the closing question.

%% file: lines.tex
For these $32$ covers, $N\le70$ and the rank-zero Jacobian supplies
a nonconstant map over $\Q$ to a rank-zero elliptic curve, even in
the absence of a rational base point. Indeed, take
$x\mapsto[i x-D_\infty]$ with $D_\infty$ the pole divisor of $j$.
Over an algebraic closure this is multiplication by $i$ followed by
a translation. No exceptional curve in \cite[Thm.~1]{hMR} has genus
one. For the upper bound we need only the global list of that theorem.

\paragraph{Upper bound without assigning database labels.}
The models in \cite[Table~1]{hMR} give $52$ distinct non-CM invariants.
Test each one on every remaining cover. Take primes $5\le p<400$
away from $N$ and the numerator and denominator of $j-1728$
where the displayed model $E_{j,1}$ is integral and nonsingular
modulo $p$. Require some $y\in P(N)$ with
\[
       \det y=p,\qquad\tr y=a_p(E_{j,1})\pmod N,\qquad
       \sgn(y\bmod2)=\left(\frac{j-1728}{p}\right)
                       \quad\text{if }2\mid N .
\]
The sign is that of the permutation of the three nonzero vectors.
It is the discriminant character, which has square class $j-1728$.
These restrictions are necessary because $P$ contains $-\id$.
Of $1{,}664$ pairs only $41$ survive, giving $13$ distinct values.
The file \texttt{global-sieve.csv} gives a rejecting prime for each
of the other $1{,}623$. For example $110592$ fails at $(N,i)=(18,18)$
at $(p,a_p)=(5,-3)$. At the seven values outside the six free
families, even the possible covers are exactly the ones verified
below. No converse to the finite prime test is used.

\paragraph{Existence from torsion.}
Here is a separate check of the lower bound using explicit equations.
The file \texttt{rational-lines.csv} gives Weierstrass coefficients,
discriminants and the $22$ polynomials needed for twelve values.
Section~\ref{h:ex} treats $-13824$ directly. For each odd prime
$\ell=3,5,7,11$ that occurs, we give a squarefree rational factor
$Q$ of the $\ell$-division polynomial of degree $(\ell-1)/2$.
The roots are stable under $x(P)\mapsto x(2P)$, verified by
substitution of the duplication formula modulo $Q$. Since $2$
generates $\F_\ell^\times/\{\pm1\}$ in each case, one orbit
consists of all the abscissae of the nonzero points of one line.
The line is therefore Galois stable. In the following descriptions
we may put the stable lines in any specified positions by change
of basis. The checks of stabilizers and their orders are in
\texttt{lower.py}.

\begin{itemize}
\item At $-121,-24729001$ the displayed models have good reduction
outside $11$. For the character $\alpha$ on the line of order
$11$, its square has order dividing five, is unramified outside
$11$ and is therefore a power of the square of the mod-$11$
cyclotomic character $\chi$ by Kronecker--Weber. Indeed the
principal units at $11$ form a pro-$11$ group. Thus
$\alpha=\pm\chi^k$ elementwise with $0\le k<5$.
Since $a_5=\pm1$, the relation
$5^k+5^{1-k}\equiv\pm1\bmod11$ leaves $k=2,4$.
The two triangular groups specified by these conditions each
have order $220$ and occur among the maximal groups with $-\id$.

\item For each of the four free values of level $15$, let $h$ be
the character on the line modulo three, and let $a,b$ be the line
and quotient characters modulo five. The two abscissae on the
five-line are rational or generate $\Q(\sqrt5)$, by the listed
quadratics. Thus either $a^2=1$ or $a^2=(ab)^2$, since $ab$ is
cyclotomic. In the latter case $b^2=1$. Write $q$ for a choice
of $a$ or $b$ with $q^2=1$. The models have good reduction outside
$2,5$ and multiplicative reduction at two, since $c_4$ is odd
and the discriminant even. Inertia at two thus acts unipotently
on both torsion modules. The character $hq$ is unramified at two
and outside $3,5$. It has square class in $\{1,-3,5,-15\}$.
Each of the eight possibilities for the choice of $q$ and the
relation on $hq$ gives a triangular subgroup at both primes of
combined order $240$. These are exactly the eight groups at
$(N,i)=(15,96)$, all containing $-\id$.

\item At $-35937/4$ and $109503/64$ we have a line modulo three.
Among primitive four-torsion points modulo sign, the six
abscissae lie in three pairs according to their doubles.
The cubic factors $x^3+6x^2-6x+8$ and $x^3-3x^2+27x-57$,
respectively, each select one point modulo sign from each pair.
Indeed the doubled abscissa has minimal polynomial of degree three.
The eight such selections form one orbit under $\GL(R_4)$, as
verified on the selection $(1,0),(1,1),(2,1)$ modulo sign.
Its stabilizer has order $12$ and its product with the Borel
modulo three is the cover group \texttt{g1-N12-i32-3}. This group
is contained in \texttt{g1-N12-i16-1}. Both covers therefore
contribute on both fibers.

\item For the four values with multiplier set $W$, the exhibited
lines modulo three and seven give the product of the two Borel
conditions. This is exactly the group $P$ of index $32$ at level $21$.
\end{itemize}
These arguments prove the required occurrences. The comparison
with \cite{hData} in \texttt{row-unions.csv} is auxiliary.

\paragraph{Which covers carry the six unrestricted values?}
The previous argument suffices for the union. We can also determine
the individual non-CM incidences among the $41$ surviving pairs.
For each relevant $\ell$ the exhibited line on a model of level
$11$ or $15$ is unique. Indeed at a good prime $p\equiv1\bmod\ell$
with $\ell\parallel\#E(\F_p)$, Frobenius has both eigenvalues $1$
but is not the identity. It fixes a unique line. The witnesses
$(p,\#E(\F_p))$ are $(23,22)$ for $\ell=11$, $(11,15)$ for
$\ell=5$, and $(7,6)$ or $(19,15)$ for $\ell=3$.

In \texttt{line-characters.csv} we compute the scalar on this
line by comparing Frobenius of one nonzero point with its multiples
over $\F_{p^{\ell-1}}$. At $-121,-24729001$ the scalars at five are
$3,9$, giving $k=2,4$, respectively. At level $15$ the two index-$48$
groups impose $a^2=1$ or $b^2=1$ on the Borel product of index $24$.
Exactly one holds, since $ab$ is surjective. The two character values
of $hq$ at $7$ and $11$ distinguish $1,-3,5,-15$ by their Legendre
symbols. This selects one of the eight index-$96$ groups. Uniqueness
of the lines makes these tests independent of basis.
Thus the six values give $2+4\cdot3=14$ pairs. Adding the nine
other pairs already established gives exactly $23$. The file
\texttt{exact-pairs.csv} records them, without counting multiplicities.

%% file: quotients.tex
\paragraph{Two rank-zero quotients.}
For the covers at $(15,40)$ and $(20,30)$ we can verify the
hypothesis of \cite[Thm.~1]{hMR} directly. The following are the
traces $p+1-\#X(\F_p)$ at the primes $7,11,13,17,19,23,29$ in order
and the elliptic factors of the Jacobian up to $\Q$-isogeny.
\[
\begin{array}{c|rrrrrrr|l}
 (15,40)&3&-2&1&-4&-1&-6&8&75\mathrm b,\ 75\mathrm c\\
 (20,30)&0&0&0&0&8&0&12&80\mathrm b,\ 400\mathrm e
\end{array}
\]
The point count is as in Section~\ref{h:one}, with $f\le6$ now.
Use the lcm of the detected depths at two and three and combine
their signs by CRT. For $p>17$ also test $f=5$.
This requires $25\mid a^2-4p$ and $p$ square modulo five, hence
$p=19,29$ and $p\equiv4\bmod5$. Test $x^p=x(2P)$ on the roots $x=x(P)$ of
the five-division polynomial by clearing the duplication denominator.
This detects the scalar case exactly, since it says Frobenius
takes every nonzero vector to twice itself up to sign. A linear map
preserving every line is scalar, and $a$ determines its sign.
The independent class number counts agree.

By \cite[Thm.~A.7 and \S6.1]{hR} the possibilities are a pair of degree-one
newform orbits with repetition, or one degree-two orbit, at levels
dividing $N^2$. Here degree means the coefficient field degree.
The character has values in this field since at good primes
$p\chi(p)=a_p^2-a_{p^2}$. Level one has zero newspace. Enumerate all even
characters of orders $1,2,3,4,6$, since $\varphi$ of the order
is at most two. For a character with field degree $h$ split the
newspace through relative degree $2/h$ and take the absolute field
trace of each coefficient. For nonreal characters we retain both
conjugate listings. The calculation in \texttt{quotients.py} and
\texttt{degree-two.gp} tests $55$ pairs and $11$ quadratic listings
for the first row, $210$ pairs and $60$ listings for the second.
Only the displayed pairs remain. In the second row one quadratic
listing at level $100$ agrees through $23$, but predicts $-12$
at $29$ where the curve gives $12$. The four models numbered one
in \cite{hCr} match by conductor and trace and have rank bounds
$[0,0]$ by \texttt{ellrank}. Composing $x\mapsto[i x-D_\infty]$
with projection to an elliptic factor gives a nonconstant map,
since differences of points generate the Jacobian.

\paragraph{Non-CM exclusions.}
Use the determinant and trace part of the genus-one prime tests
on the same $52$ values. For
$(15,40)$ and $(20,30)$ every value fails. At $(12,24)$ one
cover has no real points and the other maps with degree four to
\texttt{g1-N12-i6-1}, which has no non-CM point by the bound above.
See \texttt{maps.csv} and \texttt{bounds.csv}. For the remaining
cases we use the following reductions.

%% file: local.tex
\begin{lemma}\label{h:local}
The class at $(14,48)$ with full Borel projection at seven
and the class at $(18,72)$ have empty
$\Q_2$-locus on their smooth compactifications.
\end{lemma}
\begin{proof}
It suffices to exclude points with $j\ne0,1728,\infty$. A point
on a smooth curve over $\Q_2$ would give infinitely many local points
by the implicit function theorem. For a point over an ordinary
invariant, use the frame description over $\Q_2$ to choose a basis
with image in $P$. Both groups have mod-two projection of order three.

First suppose $v_2(j)\le0$. A curve of this invariant has a rational
two-torsion point over $\Q_2$. Indeed take
$y^2+xy=x^3-36cx-c$, $c=1/(j-1728)\in\Z_2$.
The reciprocal two-division equation
$4+z-144cz^2-4cz^3=0$ has a simple zero modulo two
and hence a nonzero $2$-adic root. Quadratic twists have the
same two-torsion. The mod-two image must therefore be trivial.

Next suppose $v_2(j)>0$. Take a root $r$ of
$r^3(r^3-24)^3-j(r^3-27)=0$. It is integral and reduces to zero.
The curve $y^2+rxy+y=x^3$ has invariant $j$ and discriminant
$r^3-27$, a unit. Over a finite Galois extension the original curve
therefore has good reduction with geometric special fiber
$C:y^2+y=x^3$. Fix a lift $\sigma$ of arithmetic Frobenius at two.
The generic isomorphism from the $\sigma$-conjugate curve in these
coordinates extends with its inverse between the good models by
the N\'eron mapping property. Reduction identifies the action of
$\sigma$ on every odd-order torsion module with that of the degree-two
endomorphism $\pi$ of $C$ given by relative Frobenius followed by
the reduced isomorphism. In particular the trace on the $\ell$-adic
Tate module, $\ell$ odd, is $b=3-\deg(1-\pi)$, since the determinant
of an isogeny on this module equals its degree.

An automorphism fixing the origin sends $x$ to $Ax+B$ since
$1,x$ span the functions with poles bounded by twice the origin.
An affine fixed point of $\pi$ thus has $Ax^2+B=x$. For each of at
most two abscissae the two geometric points are exchanged by
negation. Either both or neither are fixed. As $1-\pi$ is separable
by its differential, its degree is $1,3$ or $5$, including the origin.
Hence $b\in\{-2,0,2\}$.

At level $14$ the projection modulo seven is a Borel, and
$x\bmod2=\id$ in this group precisely when
$\det x\equiv\pm1\bmod7$. Since $\det\sigma\equiv2\bmod7$, the first
case is impossible. In the second case $b^2-8$ is $3$ or $6$ modulo
seven, both nonsquares, contradicting the Borel condition.

At level $18$ the mod-three projection preserves a line.
Twist by its character, valued in $\{\pm1\}$, solely to calculate
$j$. A rational generator of order three can be placed at $(0,0)$
with tangent $y=0$. It is a flex, giving
$y^2+a_1xy+a_3y=x^3$, where $a_3\ne0$.
Setting $t=a_1^3/a_3-27\ne0$ gives
\[
 j=(t+3)^3(t+27)/t,\qquad j-1728=(t^2+18t-27)^2/t .
\]
The trivial permutation sign on two-torsion makes $j-1728$
a square, so $t$ is a square. In the original group the only
pairs of traces modulo two and nine at determinant $2$ modulo
nine are $(0,0),(1,3),(1,6)$, by direct enumeration.
If $v_2(t)\ne0$ then $v_2(j)<0$. The mod-two image is trivial
but the Tate curve description up to quadratic twist gives trace
$\pm(1+2)$ modulo nine on $\sigma$. This contradicts the pairs.

Otherwise $t\equiv1\bmod8$, so $v_2(j)=8$ and $a=u(j)/16$ is a
unit. Scaling $x=4X$, $y=8Y$ in $E_{j,1}$ gives $Y^2=X^3+aX+a$.
The cubic reduces to the irreducible separable $X^3+X+1$. Thus
$\sigma$ acts on two-torsion as a three-cycle of trace one,
whereas the trace $b$ modulo nine is neither $3$ nor $6$.
\end{proof}

%% file: direct.tex
\subsection{A direct check of the new non-CM invariant}\label{h:ex}
There is a short verification of the four classes at $-13824$
independent of the tabulated rational points.
Take the group at level $12$ with generators
\[
 [11,7,7,10],\quad[11,6,0,11],\quad[3,5,1,0],\quad[4,7,1,0].
\]
Closure gives order $192$, full determinant and omitted residues
$1,5$. The minimal level is $12$. Each of the $23$ exterior cosets
generates with the group a subgroup having all traces.
Adjoining the sign gives a group $P(12)$ of order $384$, index
$12$ and genus one. The following description is verified by
enumerating the $4{,}608$ ambient matrices in \texttt{checks/example.py}.

Label the four lines modulo three by $(1,0),(0,1),(1,1),(1,2)$
in order, numbering from zero. Require preservation of the partition
$\{0,3\}\mid\{1,2\}$. Write $\beta$ for the sign on its two blocks,
$\epsilon$ for the sign modulo two and $\delta_m$ for the sign of the
determinant modulo $m=3,4$, positive at $1$. The two additional
equations defining $P(12)$ are
\[
               \epsilon=\delta_3,\qquad \beta=\epsilon\delta_4 .
\]
For $E:y^2=x^3-96x-384$ the discriminant is $-3\cdot1536^2$,
giving the first identity. The four lines on $E[3]$ have
$x$-coordinates which are the roots of
\[
 x^4-192x^2-1536x-3072 .
\]
The three partitions into pairs give three squared sums of a pair
of roots, independent of which pair is used. Their polynomial is
\[
 z(z-192)^2+12288z-1536^2
       =(z-192)(z^2-192z+12288).
\]
Thus the partition at $192$ is rational and its pair sums are
$\pm8\sqrt3$. Choose a basis carrying this partition to the one
above, possible since $\mathrm{PGL}_2(\F_3)$ acts as $S_4$.
The block character has square class $3=(-3)(-1)$, giving the
second equation by the Weil pairing. Hence $E$ has image in $P$
and twisting by the character of $P/G$ puts the image in $G$.
Only the primes $2,3$ can occur in the squarefree twist. Any other
prime dividing it would introduce $-\id$ on inertia, since the
original $12$-torsion is unramified there.
At $13$ the trace of $E$ is $3$, and the traces above determinant
one in $G(12)$ are $2,6,7,9,10,11$. Consequently $(D/13)=-1$,
leaving $\pm2,\pm6$. The substitutions $x\mapsto\delta_4(x)x$
and $x\mapsto\delta_3(x)x$ carry $G(12)$ to conjugates of itself
by $[1,3,0,1]$ and $[3,11,1,0]$, respectively. They multiply
the twist by $-1$ and $-3$, acting transitively on the four
possibilities. In particular all four curves omit the residues
$1$ and $5$ modulo $12$ at good primes away from $6$.

To exclude additional twists in other groups, test the base
curve against each of the $198$ groups through genus two after
adjoining $-\id$. Its traces at $5,7,11$ are $-2,3,-6$.
Use the determinant, trace and, at even level, permutation sign
tests above, skipping primes dividing the level. The numbers first
excluded at these three primes are $(41,3,8)$ in genus zero,
$(53,35,6)$ in genus one and $(38,5,8)$ in genus two.
The only survivor is \texttt{B159} in \texttt{match-1.csv}.
Conjugation $H\mapsto z^{-1}Hz$ by $z=[0,1,1,2]$ carries
its original group to the displayed $G$. This check uses the
three censuses and no rational point lists. See
\texttt{three-primes.csv}.

%% file: generators.tex
\clearpage
\section{Generators and certificate parameters}\label{generators}
The label $(m,i,k)$ uses the actual modulus $m$. Matrices $[a,b,c,d']$ have rows $(a,b),(c,d')$ and act on columns. Here $s$ is the special-linear level, $d$ the degree of the $j$-map after adjoining $-\id$, and the omissions are residues modulo $m$. The last column specifies the orbit sum of Section~\ref{resolvent} and the test point of Section~\ref{ident}. The two entries marked \emph{irrat.} have no rational points.
\input{matrix-rows}
\noindent The companion file \texttt{data/comparison.csv} supplies a conjugator from each displayed subgroup to the independently generated subgroup in \texttt{data/maximal.json}. For every row the determinant image is $R_m^\times$ and all proper level projections have full trace.

%% file: matrix-rows.tex
\begin{center}
\small\setlength{\tabcolsep}{4.3pt}
\renewcommand{\arraystretch}{1.47}
\begin{tabular}{@{}llrrll@{}}
\toprule
$(m,i,k)$ & Generators modulo $m$ & $s$ & $d$ & Omitted & $(h,k_0,t_0)$\\
\midrule
$(2,1,1)$ & $[1,1,0,1]$ & $2$ & $3$ & $1$ & $\mathrm{direct}$\\
\addlinespace[3pt]
$(3,1,1)$ & $[1,1,0,1]\,[1,0,0,2]$ & $3$ & $4$ & $1$ & $(1,0,1)$\\
$(3,1,2)$ & $[1,1,0,1]\,[2,0,0,1]$ & $3$ & $4$ & $1$ & $(1,1,1)$\\
\addlinespace[3pt]
$(4,1,1)$ & $[1,1,0,3]\,[3,2,0,3]\,[1,1,1,2]$ & $4$ & $2$ & $1$ & $(3,0,-1)$\\
\addlinespace[3pt]
$(5,1,1)$ & $[1,1,0,1]\,[1,0,0,2]$ & $5$ & $12$ & $1$ & $(1,0,-1)$\\
$(5,1,2)$ & $[1,1,0,1]\,[4,0,0,2]$ & $5$ & $12$ & $3,4$ & $(1,1,-1)$\\
$(5,2,1)$ & $[1,1,0,1]\,[2,0,0,1]$ & $5$ & $12$ & $1$ & $(1,1,-1)$\\
$(5,2,2)$ & $[1,1,0,1]\,[2,0,0,4]$ & $5$ & $12$ & $3,4$ & $(1,1,-1)$\\
\addlinespace[3pt]
$(6,1,1)$ & $[1,1,0,5]\,[5,1,3,2]\,[3,2,4,3]$ & $6$ & $6$ & $3$ & $(4,0,-1)$\\
$(6,2,1)$ & $[1,1,0,5]\,[1,2,0,1]\,[2,3,3,5]$ & $6$ & $8$ & $3$ & $(4,0,-2)$\\
$(6,3,1)$ & $[5,0,0,1]\,[5,5,0,5]\,[4,3,3,1]$ & $6$ & $4$ & $1$ & $(3,0,1)$\\
$(6,3,2)$ & $[1,0,0,5]\,[5,5,0,5]\,[4,3,3,1]$ & $6$ & $4$ & $1$ & $(3,1,1)$\\
\addlinespace[3pt]
$(7,1,1)$ & $[1,1,0,1]\,[1,0,0,3]$ & $7$ & $24$ & $1$ & $(1,0,-1)$\\
$(7,1,2)$ & $[1,1,0,1]\,[6,0,0,2]$ & $7$ & $24$ & $4,6$ & $(1,1,-1)$\\
$(7,2,1)$ & $[1,1,0,1]\,[3,0,0,1]$ & $7$ & $24$ & $1$ & $(1,1,-1)$\\
$(7,2,2)$ & $[1,1,0,1]\,[2,0,0,6]$ & $7$ & $24$ & $4,6$ & $(1,1,-2)$\\
$(7,3,1)$ & $[1,1,0,1]\,[5,0,0,2]$ & $7$ & $24$ & $3,5,6$ & $(1,1,-1)$\\
$(7,3,2)$ & $[1,1,0,1]\,[2,0,0,5]$ & $7$ & $24$ & $3,5,6$ & $(1,1,-2)$\\
\addlinespace[3pt]
$(8,1,1)$ & $[1,1,0,7]\,[3,0,0,7]\,[5,5,5,2]$ & $4$ & $8$ & $6$ & $(1,1,-1)$\\
$(8,2,1)$ & $[5,6,6,7]\,[3,0,0,7]\,[5,5,5,2]$ & $4$ & $8$ & $6$ & $\mathrm{irrat.}$\\
\addlinespace[3pt]
$(9,1,1)$ & $[1,3,0,1]\,[5,0,3,2]\,[4,2,0,5]$ & $9$ & $36$ & $3,6$ & $(2,1,-2)$\\
$(9,2,1)$ & $[2,1,0,5]\,[4,0,3,5]$ & $9$ & $36$ & $3,6$ & $(2,1,0)$\\
$(9,3,1)$ & $[1,3,0,1]\,[5,2,3,5]\,[4,0,0,5]$ & $9$ & $36$ & $3,6$ & $(2,1,-2)$\\
$(9,4,1)$ & $[0,2,4,1]\,[4,3,5,4]\,[4,5,0,5]$ & $9$ & $27$ & $3,6$ & $(2,1,0)$\\
$(9,5,1)$ & $[5,7,2,8]\,[1,0,0,4]$ & $9$ & $18$ & $3,6$ & $\mathrm{irrat.}$\\
\bottomrule\end{tabular}\end{center}
\clearpage\subsection*{Generators and certificate parameters, levels 10 to 28}
\begin{center}
\small\setlength{\tabcolsep}{4.3pt}
\renewcommand{\arraystretch}{1.47}
\begin{tabular}{@{}llrrll@{}}
\toprule
$(m,i,k)$ & Generators modulo $m$ & $s$ & $d$ & Omitted & $(h,k_0,t_0)$\\
\midrule
$(10,1,1)$ & $[9,9,0,9]\,[6,5,5,1]\,[1,0,0,3]$ & $10$ & $12$ & $1$ & $(3,1,-2)$\\
$(10,1,2)$ & $[9,9,0,9]\,[6,5,5,1]\,[9,0,0,3]$ & $10$ & $12$ & $3,9$ & $(3,1,-1)$\\
$(10,2,1)$ & $[9,9,0,9]\,[6,5,5,1]\,[3,0,0,9]$ & $10$ & $12$ & $3,9$ & $(3,0,-2)$\\
$(10,2,2)$ & $[9,9,0,9]\,[6,5,5,1]\,[7,0,0,1]$ & $10$ & $12$ & $1$ & $(3,0,-2)$\\
$(10,3,1)$ & $[4,9,9,6]\,[1,3,9,8]\,[9,0,0,1]$ & $10$ & $30$ & $5$ & $(2,1,0)$\\
\addlinespace[3pt]
$(12,1,1)$ & $[7,7,0,5]\,[5,7,3,2]\,[2,9,9,8]$ & $12$ & $8$ & $1,3,5$ & $(3,0,-1)$\\
$(12,2,1)$ & $[5,8,0,1]\,[5,11,0,11]\,[7,6,3,7]$ & $12$ & $16$ & $5,7$ & $(4,0,-1)$\\
$(12,3,1)$ & $[5,11,0,11]\,[5,11,0,7]\,[2,1,9,11]$ & $12$ & $16$ & $5,7$ & $(4,0,-1)$\\
$(12,4,1)$ & $[5,1,3,2]\,[7,6,0,11]\,[7,0,0,7]$ & $6$ & $8$ & $8,10$ & $(3,0,-1)$\\
$(12,4,2)$ & $[5,1,3,2]\,[11,6,0,7]\,[7,0,0,7]$ & $6$ & $8$ & $8,10$ & $(3,1,-1)$\\
\addlinespace[3pt]
$(14,1,1)$ & $[9,2,1,9]\,[12,5,11,6]$ & $14$ & $24$ & $11,13$ & $(3,0,-1)$\\
$(14,1,2)$ & $[13,0,3,1]\,[6,1,9,7]$ & $14$ & $24$ & $1$ & $(3,0,-1)$\\
$(14,2,1)$ & $[1,11,4,7]\,[9,4,13,7]$ & $14$ & $24$ & $1$ & $(3,0,-1)$\\
$(14,2,2)$ & $[0,9,9,3]\,[1,6,7,13]$ & $14$ & $24$ & $11,13$ & $(3,0,-1)$\\
$(14,3,1)$ & $[9,4,3,5]\,[1,7,11,6]$ & $14$ & $24$ & $3,5,13$ & $(3,0,-1)$\\
$(14,3,2)$ & $[7,13,3,0]\,[1,12,3,13]$ & $14$ & $24$ & $3,5,13$ & $(3,0,-1)$\\
$(14,4,1)$ & $[9,3,13,6]\,[1,6,7,3]$ & $14$ & $16$ & $7$ & $(4,0,-1)$\\
$(14,5,1)$ & $[3,7,9,2]\,[6,13,7,11]$ & $14$ & $48$ & $7$ & $(2,1,0)$\\
$(14,6,1)$ & $[5,1,7,4]\,[7,13,9,10]$ & $14$ & $48$ & $4,6$ & $(1,1,0)$\\
$(14,6,2)$ & $[9,11,7,12]\,[7,11,9,12]$ & $14$ & $48$ & $8$ & $(1,0,0)$\\
$(14,7,1)$ & $[3,1,1,10]\,[9,7,11,6]$ & $14$ & $48$ & $8$ & $(1,1,-1)$\\
$(14,7,2)$ & $[0,3,9,13]\,[9,11,13,4]$ & $14$ & $48$ & $4,6$ & $(1,1,-1)$\\
\addlinespace[3pt]
$(28,1,1)$ & $[5,19,21,8]\,[9,3,14,1]\,[1,10,0,17]$ & $28$ & $16$ & $7$ & $(3,0,-1)$\\
$(28,2,1)$ & $[5,9,19,10]\,[2,23,13,5]\,[27,10,14,11]$ & $14$ & $48$ & $6,8,18,24$ & $(1,1,0)$\\
$(28,2,2)$ & $[4,19,11,9]\,[3,12,2,5]\,[22,9,9,19]$ & $14$ & $48$ & $20,22$ & $(1,1,0)$\\
$(28,3,1)$ & $[20,1,5,7]\,[15,14,2,11]\,[7,12,10,21]$ & $14$ & $48$ & $20,22$ & $(1,1,-1)$\\
$(28,3,2)$ & $[17,5,3,24]\,[26,19,1,23]\,[0,13,27,5]$ & $14$ & $48$ & $6,8,18,24$ & $(1,1,-1)$\\
\bottomrule\end{tabular}\end{center}

%% file: formulas.tex
\clearpage
\section{Functions for the 50 rational families}\label{formulas}
In this appendix $j_{m,i}$ is common to all $k$ in the row, and $d_{m,i}$ denotes $d_{m,i,1}$ up to squares. A factor in the last column means that $k=2$ is also present and its twist is this factor times the first. A dash means that only $k=1$ occurs. A star permits every nonzero rational twist. We omit the argument $t$ and use
\[
 [c_n,\ldots,c_0]=c_n t^n+\cdots+c_1t+c_0.
\]
Evaluate each rational function after cancellation, including compositions. The numbering is fixed by the matrices in Appendix~\ref{generators}.

\subsection*{Levels 2, 3, 4, 5, 6, 8 and 10}
Put
\begin{align*}
 J_3&=27(t+1)(t+9)^3/t^3,& e&=6(t+1)(t+9)/(t^2-18t-27),\\
 H&=t^2-11t-1,& b&=t^2+1,\\
 F_1&=[1,-12,14,12,1],& Q_1&=[1,-18,74,18,1],\\
 F_2&=[1,228,494,-228,1],& Q_2&=[1,-522,-10006,522,1],\\
 P&=t^2+2t-2,& R&=t^2+10t-2.
\end{align*}
For the last row put $g=[3,12,80,50,-20,-8,8]/((t-1)^2(t^2+3t+1)^2)$.
\begin{center}
\renewcommand{\arraystretch}{1.57}
\begin{tabular}{@{}llll@{}}
\toprule
$(m,i)$ & $j_{m,i}$ & $d_{m,i}$ & Factor\\
\midrule
$(2,1)$ & $256(t+1)^3/t$ & $\ast$ & --\\
$(3,1)$ & $J_3$ & $e$ & $-3$\\
$(4,1)$ & $1728-t^2$ & $t(t^2-1728)$ & --\\
$(5,1)$ & $F_1^3/(t^5H)$ & $-b Q_1/(2F_1)$ & $5$\\
$(5,2)$ & $F_2^3/(tH^5)$ & $-b Q_2/(2F_2)$ & $5$\\
$(6,1)$ & $2^{10}3^3t^3(1-4t^3)$ & $\ast$ & --\\
$(6,2)$ & $-27(t^2-9)^3(t^2-1)/t^6$ & $\ast$ & --\\
$(6,3)$ & $J_3$ & $-te$ & $-3$\\
$(8,1)$ & $-4P^3 R/t^4$ & $\dfrac{P R}{(t^2+2)(t^2+8t-2)}$ & --\\[4pt]
$(10,1)$ & $F_1^3/(t^5H)$ & $-2tH F_1/(bQ_1)$ & $5$\\
$(10,2)$ & $F_2^3/(tH^5)$ & $-10tH F_2/(bQ_2)$ & $5$\\
$(10,3)$ & $g^3(g^2+5g+40)$ & $\ast$ & --\\
\bottomrule
\end{tabular}
\end{center}

\clearpage
\begingroup\small
\subsection*{Levels 7 and 14, first three indices}
In this part only, put
\begin{align*}
 a&=t^2-t+1,\qquad f=t^3-8t^2+5t+1,\qquad q_1=t(t-1)f,\\
 b&=[1,-11,30,-15,-10,5,1],\qquad c=[1,229,270,-1695,1430,-235,1],\\
 r&=t^3-2t^2-t+1,\qquad s=t^3-t^2-2t+1,\\
 z&=(t^2-3t-3)a(3t^2-9t+5)(5t^2-t-1),\\
 H_1&=[1,-18,117,-354,570,-486,273,-222,174,-46,-15,6,1],\\
 H_2&=[1,-522,-8955,37950,-70998,131562,-253239,\\
    &\hspace{34mm}316290,-218058,80090,-14631,510,1],\\
 H_3&=[1,-6,17,-24,9]\,[3,-4,-5,-2,-1]\,[9,-12,-1,8,-3].
\end{align*}
In all six rows $k=2$ multiplies the given twist by $-7$.
\begin{center}
\renewcommand{\arraystretch}{1.43}
\begin{tabular}{@{}clll@{}}
\toprule
$i$ & $j_{7,i}=j_{14,i}$ & $d_{7,i}$ & $d_{14,i}$\\
\midrule
1 & $(ab)^3/(t^7(t-1)^7 f)$ & $-H_1/(2ab)$ & $-7q_1d_{7,1}$\\
2 & $(ac)^3/(t(t-1) f^7)$ & $-H_2/(2ac)$ & $q_1d_{7,2}$\\
3 & $-z^3/(rs^7)$ & $7H_3/(2z)$ & $rs\,d_{7,3}$\\
\bottomrule
\end{tabular}
\end{center}
The machine formula for the last entry uses $49rs\,d_{7,3}$, in the same square class.

\subsection*{Level 9}
All four twists are free, with only $k=1$. Set
\begin{align*}
 U_1&=[1,9,-9,-9],\qquad U_2=[1,3,-9,-3],\qquad U_3=[1,-3,-9,3],\\
 b_1&=-6(t^3-9t)/U_1,\qquad b_2=-3U_1/U_2,\qquad b_3=3U_2/U_3,\\
 g_1&=729/(b_1^3-27),\qquad g_2=b_2(b_2^2+9b_2+27),\qquad g_3=b_3^3.
\end{align*}
Then $j_{9,i}=(g_i+3)^3(g_i+27)/g_i$ for $i=1,2,3$, and
\[
 j_{9,4}=\frac{3^7(t^2-1)^3[1,3,6,1,-3,12,16]^3[2,3,-3,-5]}{(t^3-3t-1)^9}.
\]

\subsection*{Level 12}
With $J(x)=-(x^2-27)(x^2-3)^3/x^2$, the four rows are
\begin{center}
\renewcommand{\arraystretch}{1.43}
\begin{tabular}{@{}clll@{}}
\toprule
$i$ & $j_{12,i}$ & $d_{12,i}$ & Factor\\
\midrule
1 & $J(t)$ & $\dfrac{-3t(t^2-27)(t^2-3)}{t^4-18t^2-27}$ & --\\[4pt]
2 & $J(6t^2)$ & $\ast$ & --\\
3 & $J(-2t^2)$ & $\ast$ & --\\
4 & $\dfrac{(27t^2+1)(243t^2+1)^3}{t^2}$ & $\dfrac{6(27t^2+1)(243t^2+1)}{19683t^4+486t^2-1}$ & $-3$\\[4pt]
\bottomrule
\end{tabular}
\end{center}

\clearpage
\endgroup
\subsection*{Remaining level 14 rows and level 28}
For $\epsilon=\pm1$ use the functions
\begin{align*}
 A_\epsilon(x)&=49x^4+13\epsilon x^2+1,\qquad
 B_\epsilon(x)=2401x^4+245\epsilon x^2+1,\\
 C_\epsilon(x)&=823543x^8+235298\epsilon x^6+21609x^4+490\epsilon x^2-1,\\
 L_\epsilon(x)&=\epsilon A_\epsilon(x) B_\epsilon(x)^3/x^2,\qquad
 D_+(x)=-\frac{A_+(x) C_+(x)}{14x^8 B_+(x)}.
\end{align*}
Define
\begin{align*}
 x_5&=-\frac{[1,546,-10003,-205807]}{[13,-777,-43414,504259]},\\
 x_6&=-\frac{4(t+2)(5t+33)(t+25)}{[71,357,-5243,-23513]},\\
 x_7&=\frac{[91,-42,-28,8]}{28t(t-2)(5t-2)},\\
 J_4&=-\frac{(49t^4-1715t^2+2401)^3(49t^4-91t^2+49)}{823543t^{14}}.
\end{align*}
\begin{center}
\renewcommand{\arraystretch}{1.6}
\begin{tabular}{@{}clll@{}}
\toprule
$(m,i)$ & $j_{m,i}$ & $d_{m,i}$ & Factor\\
\midrule
$(14,4)$ & $J_4$ & $\ast$ & --\\
$(14,5)$ & $L_+(x_5)$ & $\ast$ & --\\
$(14,6)$ & $L_+(x_6)$ & $D_+(x_6)$ & $-7$\\
$(14,7)$ & $L_+(x_7)$ & $D_+(x_7)$ & $-7$\\
$(28,1)$ & $L_-(t)$ & $-7t A_-(t)B_-(t)/C_-(t)$ & --\\
$(28,2)$ & $L_+(x_6)$ & $-D_+(x_6)$ & $-7$\\
$(28,3)$ & $L_+(x_7)$ & $-D_+(x_7)$ & $-7$\\
\bottomrule
\end{tabular}
\end{center}

\subsection*{Specialization at infinity}
For a reduced fraction $J/K$, the value at infinity is admissible precisely if $J,K,1728K-J$ all have the same degree. This occurs for every listed $k$ at the following nine pairs, giving 15 labels in all.
\[
 (7,3),\ (9,3),\ (9,4),\ (14,3),\ (14,5),\ (14,6),\ (14,7),\ (28,2),\ (28,3).
\]
Use the ratio of the leading coefficients of $J,K$ for $j$. For a prescribed twist $f/g$, take the ratio of its leading coefficients modulo squares. Indeed the degree difference is even, and this removes just the power of $1/t$ from the local representative. For instance $(7,3,1)$ gives $j=-3375$ and square class $63/10$, and $(9,3,1)$ gives $j=54000$ with free twist. Corollary~\ref{infinity} gives all necessary affine substitutes and the single exception.